\documentclass[reqno]{amsart}

\usepackage[showerrors]{silence}
\usepackage{imakeidx}
\makeindex[intoc]

\author{Leonard Tomczak}

\usepackage[utf8]{inputenc}

\usepackage[T1]{fontenc}
\usepackage[backend=biber, 
style=alphabetic,
doi=false,
isbn=false,
eprint=false,
giveninits=true,
useprefix=true,
dateabbrev=false,
maxbibnames=6,
maxcitenames=6,
maxalphanames=6,
urldate=long,
]
{biblatex}
\AtEveryBibitem{\clearfield{pages}} 
\AtEveryBibitem{\clearfield{language}}
\AtEveryBibitem{\clearlist{language}}

\DeclareFieldFormat{postnote}{#1} 
\DeclareFieldFormat{multipostnote}{#1}

\DeclareLabelalphaNameTemplate{%
  \namepart[use=true, pre=true, strwidth=1, compound=true]{prefix}%
  \namepart{family}%
}
\DeclareLabelalphaNameTemplate[hyphenated]{%
  \namepart[use=true, pre=true, strwidth=1, compound=true]{prefix}%
  \namepart[strwidth=1, compound=true]{family}%
}
\DeclareSourcemap{%
  \maps[datatype=bibtex]{%
    \map{%
      \step[fieldsource=author, match=\regexp{Lowry-Duda}, final]%
      \step[fieldset=options, fieldvalue={labelalphanametemplatename=hyphenated}]%
    }%
  }%
}

\usepackage{amsmath}
\usepackage{mathtools}
\usepackage{amssymb}

\usepackage{stmaryrd}

\usepackage{bbm}

\usepackage{amsthm}
\usepackage{adjustbox}

\usepackage{float} 

\usepackage{graphicx}
\usepackage{subcaption}

\usepackage{caption}

\usepackage{diagbox}

\usepackage{bm} 

\usepackage[left=3cm,right=3cm]{geometry}

\usepackage{xspace}

\usepackage[table,dvipsnames]{xcolor}

\usepackage{tikz-cd}

\usepackage{spectralsequences}

\usepackage[shortlabels]{enumitem}
\usepackage{crossreftools}

\usepackage{stackrel}

\usepackage{fncylab}
\labelformat{equation}{(#1)}

\usepackage[
colorlinks = false,
pdfpagelabels,
pdfstartview = FitH,
bookmarksopen = true,
bookmarksnumbered = true,
linkcolor = black,
citebordercolor=violet,
urlbordercolor = blue,
plainpages = false,
hypertexnames = false,
citecolor = black,
] {hyperref}

\usepackage{hyperxmp}

\usepackage{longtable}
\usepackage{booktabs}

\makeatletter
\AtBeginDocument{

  \hypersetup{
    keeppdfinfo,
    pdfauthor={Leonard Tomczak},
    pdftitle={\@title}
  }}
\makeatother

\usepackage[capitalize]{cleveref}

\crefname{figure}{Figure}{Figures}
\Crefname{fig}{Figure}{Figures}
\Crefname{thm}{Theorem}{Theorems}
\Crefname{theorem}{Theorem}{Theorems}
\Crefname{lem}{Lemma}{Lemmas}
\Crefname{lemma}{Lemma}{Lemmas}
\Crefname{prop}{Proposition}{Propositions}
\Crefname{proposition}{Proposition}{Propositions}
\Crefname{cor}{Corollary}{Corollaries}
\Crefname{corollary}{Corollary}{Corollaries}
\Crefname{section}{Section}{Sections}

\usepackage{etoolbox}
\makeatletter
\patchcmd{\chapter}{\if@openright\cleardoublepage\else\clearpage\fi}{}{}{}
\makeatother

\DeclareFontFamily{U}{wncy}{}
\DeclareFontShape{U}{wncy}{m}{n}{<->wncyr10}{}
\DeclareSymbolFont{mcy}{U}{wncy}{m}{n}
\DeclareMathSymbol{\Sha}{\mathord}{mcy}{"58} 

\newcommand{\abs}[1]{\ensuremath{\left\vert#1\right\vert}}
\newcommand{\fabs}[1]{\ensuremath{\vert#1\vert}}
\newcommand{\norm}[1]{\left\lVert#1\right\rVert}

\newcommand{\vertiii}[1]{{\left\vert\kern-0.25ex\left\vert\kern-0.25ex\left\vert #1 
    \right\vert\kern-0.25ex\right\vert\kern-0.25ex\right\vert}}

  \newcommand\legendre[2]{\left(\frac{#1}{#2}\right)}

\newcommand{\lquot}{\!\setminus\!}

\usepackage{bbm}

\newcommand{\what}{\widehat}
\newcommand{\wtilde}{\widetilde}

\newcommand{\wcheck}{\widecheck}

\newcommand{\cusp}{\mathrm{cusp}}

\newcommand{\Z}{\mathbb Z}
\newcommand{\Q}{\mathbb Q}

\newcommand{\R}{\mathbb R}

\newcommand{\C}{\mathbb C}
\NewCommandCopy{\oldH}{\H}
\renewcommand{\H}{\TextOrMath{\oldH}{\mathbb{H}}}
\newcommand{\G}{\mathbb G}
\renewcommand{\P}{\mathbb P}
\newcommand{\F}{\mathbb F}

\newcommand{\A}{\mathbb A}

\let\parS\S
\renewcommand{\S}{\mathbb S}

\newcommand{\one}{\mathbbm1}

\newcommand{\fc}{\mathfrak c}
\newcommand{\fp}{\mathfrak p}
\newcommand{\fP}{\mathfrak P}

\newcommand{\fg}{\mathfrak g}

\newcommand{\BB}{\mathcal B}
\newcommand{\CC}{\mathcal C}
\newcommand{\DD}{\mathcal D}
\newcommand{\GG}{\mathcal G}
\newcommand{\FF}{\mathcal F}

\newcommand{\WW}{\mathcal W}

\newcommand{\MM}{\mathcal M}

\newcommand{\XX}{\mathcal X}

\renewcommand{\AA}{\mathcal A}
\newcommand{\CHom}{\mathcal{H}\kern -.5pt om}
\newcommand{\CExt}{\mathcal{E}\kern -.5pt xt}
\newcommand{\epsi}{\varepsilon}

\newcommand{\disc}{\operatorname{disc}}

\renewcommand{\O}{\mathcal O}

\DeclareMathOperator{\tr}{tr}

\DeclareMathOperator{\End}{End}
\DeclareMathOperator{\Aut}{Aut}
\newcommand{\GL}{\mathrm{GL}}
\newcommand{\PGL}{\mathrm{PGL}}

\newcommand{\gO}{\mathrm{O}}

\newcommand{\fgl}{\mathfrak{gl}}
\newcommand{\SL}{\mathrm{SL}}

\newcommand{\fsl}{\mathfrak{sl}}

\newcommand{\PSO}{\mathrm{PSO}}

\newcommand{\SO}{\mathrm{SO}}

\DeclareMathOperator{\Li}{Li}

\DeclareMathOperator{\Sym}{Sym}

\DeclareMathOperator{\vol}{vol}

\DeclareMathOperator{\Res}{Res}

\newcommand{\id}{\mathrm{id}}

\DeclareMathOperator{\diag}{diag}

\DeclareMathOperator{\Hom}{Hom}

\DeclareMathOperator{\supp}{supp}

\DeclareMathOperator{\cInd}{\mathit{c-}Ind}

\let\Re\relax
\DeclareMathOperator{\Re}{Re}

\renewcommand{\subset}{\subseteq}

\makeatletter
\@ifundefined{ifGlobalTheoremNumbering}{%
  \newif\ifGlobalTheoremNumbering
  \GlobalTheoremNumberingfalse
}{}
\makeatother

 \makeatletter
 \@ifclassloaded{amsart}{
\renewcommand{\subsection}{%
  \@startsection{subsection}{2}%
    {\z@}%
    {1.25ex \@plus 1ex \@minus .2ex}
    {2ex \@plus .2ex}
    {\normalfont\bfseries}}

\renewcommand{\section}{%
  \@startsection{section}{1}%
    {\z@}%
    {3ex \@plus 1ex \@minus .2ex}
    {3ex \@plus .2ex}
    {\normalfont\scshape\centering}} 
 }{}
\makeatother

\ifdefstring{\ColoredTheorems}{true}{
    \usepackage{thmtools}
    \usepackage[framemethod=TikZ]{mdframed}
    \usepackage{footnote}

    \declaretheoremstyle[bodyfont = \itshape,
        mdframed={
            skipabove=4pt
            linewidth=2pt,
            rightline=false, topline=false, bottomline=false,
            linecolor=ForestGreen, backgroundcolor=ForestGreen!5,
        }
      ]{theoremgreen}

      \declaretheoremstyle[bodyfont = \itshape,
        mdframed={
            skipabove=4pt
            linewidth=2pt,
            rightline=false, topline=false, bottomline=false,
            linecolor=YellowOrange, backgroundcolor=YellowOrange!5,
        }
      ]{theoremorange}

      \declaretheoremstyle[bodyfont = \itshape,
        mdframed={
            skipabove=6pt
            linewidth=2pt,
            rightline=false, topline=false, bottomline=false,
            linecolor=CornflowerBlue, backgroundcolor=CornflowerBlue!5,
        }
      ]{theoremblue}

      \declaretheoremstyle[
        mdframed={
            skipabove=6pt
            linewidth=2pt,
            rightline=false, topline=false, bottomline=false,
            linecolor=TealBlue, backgroundcolor=TealBlue!5,
        }
      ]{theoremtealblue}
      \declaretheoremstyle[
        mdframed={
            skipabove=6pt
            linewidth=2pt,
            rightline=false, topline=false, bottomline=false,
            linecolor=Fuchsia, backgroundcolor=Fuchsia!5,
        }
      ]{theoremfuchsia}
      \declaretheoremstyle[
        mdframed={
            skipabove=6pt
            linewidth=2pt,
            rightline=false, topline=false, bottomline=false,
            linecolor=GreenYellow, backgroundcolor=GreenYellow!5,
        }
      ]{theoremGreenYellow}

      \declaretheoremstyle[]{empty}

    \declaretheorem[style=theoremgreen, name=Theorem, numberwithin=section]{theorem}
    \declaretheorem[style=theoremgreen, name=Theorem, numbered = no]{theorem*}
    \declaretheorem[style=theoremgreen, name=Corollary, sharenumber=theorem]{corollary}
    \declaretheorem[style=theoremgreen, name=Corollary, numbered = no]{corollary*}
    \declaretheorem[style=theoremgreen, name=Proposition, sharenumber=theorem]{proposition}
    \declaretheorem[style=theoremgreen, name=Proposition, numbered = no]{proposition*}
    \declaretheorem[style=theoremblue, name=Lemma, sharenumber=theorem]{lemma}
    \declaretheorem[style=theoremblue, name=Lemma, sharenumber=theorem, numbered = no]{lemma*}

    \declaretheorem[style=theoremorange, name=Definition, numbered = no]{definition*}
    \declaretheorem[style = theoremfuchsia, name=Remark, numbered = no]{remark*}
    \declaretheorem[style = theoremfuchsia, name=Remark, numbered = no]{remark}
    \declaretheorem[style = theoremfuchsia, name=Remarks, numbered = no]{remarks*}
    
    \declaretheorem[style = theoremtealblue, name=Example, numbered = no]{example*}
    \declaretheorem[style = theoremtealblue, name=Example, numbered = no]{example}
    \declaretheorem[style = theoremtealblue, name=Examples, numbered = no]{examples*}
    \declaretheorem[style = theoremtealblue, name=Examples]{examples}
    \declaretheorem[style = empty, name=Problem]{problem}
    \declaretheorem[style = empty, name=Problem, numbered = no]{problem*}
    \declaretheorem[style = empty, name=Solution, numbered = no]{solution*}
    \declaretheorem[style = theoremGreenYellow, name=Conjecture]{conjecture}
    \declaretheorem[style = theoremGreenYellow, name=Conjecture, numbered = no]{conjecture*}
    
    \declaretheorem[style = theoremfuchsia, name=Fact, numbered = no]{fact*}
}{
  \usepackage{thmtools}

\declaretheoremstyle[
    spaceabove=5pt plus 2pt minus 2pt,
    spacebelow=5pt plus 2pt minus 2pt,
    bodyfont=\itshape,
    headfont=\bfseries,
    headpunct={.},
    postheadspace=.5em,
]{theoremstyle}

\declaretheoremstyle[
    spaceabove=5pt plus 2pt minus 2pt,
    spacebelow=5pt plus 2pt minus 2pt,
    bodyfont=\normalfont,
    headfont=\bfseries,
    headpunct={.},
    postheadspace=.5em,
]{defstyle}

\ifGlobalTheoremNumbering
  \declaretheorem[
    style=theoremstyle,
    refname={Theorem,Theorems},
    Refname={Theorem,Theorems},
    name=Theorem
  ]{theorem}
\else
  \declaretheorem[
    style=theoremstyle,
    name=Theorem,
    refname={Theorem,Theorems},
    Refname={Theorem,Theorems},
    numberwithin=section
  ]{theorem}
\fi

\declaretheorem[
    style=theoremstyle,
    name=Theorem,
    numbered=no,
]{theorem*}

\declaretheorem[
    style=theoremstyle,
    name=Corollary,
    sharenumber=theorem,
    refname={Corollary,Corollaries},
    Refname={Corollary,Corollaries},
]{corollary}

\declaretheorem[
    style=theoremstyle,
    name=Corollary,
    numbered=no,
]{corollary*}

\declaretheorem[
    style=theoremstyle,
    name=Proposition,
    sharenumber=theorem,
    refname={Proposition,Propositions},
    Refname={Proposition,Propositions},
]{proposition}

\declaretheorem[
    style=theoremstyle,
    name=Proposition,
    numbered=no,
]{proposition*}

\declaretheorem[
    style=theoremstyle,
    name=Definition,
    sharenumber=theorem,
    refname={Definition,Definitions},
    Refname={Definition,Definitions},
]{definition}

\declaretheorem[
    style=theoremstyle,
    name=Definition,
    numbered=no,
]{definition*}

\declaretheorem[
    style=theoremstyle,
    name=Lemma,
    sharenumber=theorem,
    refname={Lemma,Lemmas},
    Refname={Lemma,Lemmas},
]{lemma}

\declaretheorem[
    style=theoremstyle,
    name=Lemma,
    numbered=no,
]{lemma*}

\declaretheorem[
    style=theoremstyle,
    name={Satz + Def.},
    sharenumber=theorem,
    refname={Satz + Def.,Satz + Def.},
    Refname={Satz + Def.,Satz + Def.},
]{theoremdef}

\declaretheorem[
    style=defstyle,
    name=Remark,
    refname={Remark,Remarks},
    Refname={Remark,Remarks},
]{remark}

\declaretheorem[
    style=defstyle,
    name=Remark,
    numbered=no,
]{remark*}

\declaretheorem[
    style=defstyle,
    name=Remarks,
    numbered=no,
]{remarks*}

\declaretheorem[
    style=defstyle,
    name=Example,
    refname={Example,Examples},
    Refname={Example,Examples},
]{example}

\declaretheorem[
    style=defstyle,
    name=Example,
    numbered=no,
]{example*}

\declaretheorem[
    style=defstyle,
    name=Examples,
    refname={Examples,Examples},
    Refname={Examples,Examples},
]{examples}

\declaretheorem[
    style=defstyle,
    name=Examples,
    numbered=no,
]{examples*}

\declaretheorem[
    style=defstyle,
    name=Conjecture,
    sharenumber=theorem,
    refname={Conjecture,Conjectures},
    Refname={Conjecture,Conjectures},
]{conjecture}

\declaretheorem[
    style=defstyle,
    name=Conjecture,
    numbered=no,
]{conjecture*}

\declaretheorem[
    style=defstyle,
    name=Problem,
    sharenumber=theorem,
    refname={Problem,Problems},
    Refname={Problem,Problems},
]{problem}
\declaretheorem[
    style=defstyle,
    name=Problem,
    numbered = no
]{problem*}

\declaretheorem[
    style=defstyle,
    name=Solution,
    numbered = no
]{solution*}
}

 \newboolean{drawpics} 
 
\setboolean{drawpics}{true} 

\allowdisplaybreaks

\DeclareFontFamily{U}{mathx}{\hyphenchar\font45}
\DeclareFontShape{U}{mathx}{m}{n}{
      <5> <6> <7> <8> <9> <10>
      <10.95> <12> <14.4> <17.28> <20.74> <24.88>
      mathx10
      }{}
\DeclareSymbolFont{mathx}{U}{mathx}{m}{n}
\DeclareFontSubstitution{U}{mathx}{m}{n}
\DeclareMathAccent{\widecheck}{0}{mathx}{"71}
\DeclareMathAccent{\wideparen}{0}{mathx}{"75}

\makeatletter

\newcommand*\wthelper[2]{%
        \hbox{\dimen@\accentfontxheight#1%
                \accentfontxheight{#1}1.2\dimen@
                $\m@th#1\widetilde{#2}$%
                \accentfontxheight#1\dimen@
        }%
}

\newcommand*\whhelper[2]{%
        \hbox{\dimen@\accentfontxheight#1%
                \accentfontxheight{#1}1.1\dimen@
                $\m@th#1\widehat{#2}$%
                \accentfontxheight#1\dimen@
        }%
}

\newcommand*\accentfontxheight[1]{%
        \fontdimen5\ifx#1\displaystyle
                \textfont
        \else\ifx#1\textstyle
                \textfont
        \else\ifx#1\scriptstyle
                \scriptfont
        \else
                \scriptscriptfont
        \fi\fi\fi3
}
\makeatother

\usepackage{scalerel,stackengine}
\stackMath
\newcommand\reallywidehat[1]{%
\savestack{\tmpbox}{\stretchto{%
  \scaleto{%
    \scalerel*[\widthof{\ensuremath{#1}}]{\kern-.6pt\bigwedge\kern-.6pt}%
    {\rule[-\textheight/2]{1ex}{\textheight}}
  }{\textheight}%
}{0.5ex}}%
\stackon[1pt]{#1}{\tmpbox}%
}

\makeatletter
\newcommand\mathcircled[1]{%
  \mathpalette\@mathcircled{#1}%
}
\newcommand\@mathcircled[2]{%
  \tikz[baseline=(math.base)] \node[draw,circle,inner sep=1pt] (math) {$\m@th#1#2$};%
}
\newcommand\mathcircledsmall[1]{%
  \mathpalette\@mathcircled{#1}%
}
\newcommand\@mathcircledsmall[2]{%
  \tikz[overlay,baseline=(math.base)] \node[draw,circle,inner sep=.5pt] (math) {$\m@th#1#2$};%
}
\makeatother

\title[Murmurations for $\GL_n$]{Murmurations for $\GL_n$}

\usepackage{longtable}
\usepackage{booktabs}

\makeatletter
\renewcommand{\l@section}{\@tocline{1}{.5\baselineskip plus 1pt}{0pt}{2.5em}{}}
\renewcommand{\l@subsection}{\@tocline{2}{.5\baselineskip plus 1pt}{2.5em}{3.5em}{}}
\makeatother

\numberwithin{theorem}{section}
\begin{document}
\begin{abstract}
    We prove a murmuration result in the depth aspect for a family of automorphic representations of $\mathrm{GL}_n$ with $n$ an odd prime. More precisely, we consider the family of cuspidal automorphic representations on $\mathrm{GL}_n$ with trivial central character that have supercuspidal components at primes in a fixed set $S$, are unramified at all other finite primes and spherical at infinity.
    
    We also introduce the notion of an \textit{adelic murmuration density} which captures the dependence of murmurations on both the archimedean and nonarchimedean properties of the ratio of the Hecke prime to the conductor. In particular, it is the murmuration limit without prime averaging. After prime averaging we recover the usual notion of murmuration density in the sense of Sarnak.
\end{abstract}
\address{Department of Mathematics, Evans Hall, University of California, Berkeley, CA 94720, USA}
\email{leonard.tomczak@berkeley.edu}
\maketitle
\tableofcontents

\section{Introduction}
Murmurations refer to oscillatory patterns in the averages of coefficients in certain families of automorphic $L$-functions, in particular when weighted by root number. In previous work \cite{TomMDAMM}, building on \cite{BKLMYMurms}, the author proved several murmuration results for families of automorphic representations on $\GL_2$ whose conductors are powers of a fixed prime. Here we consider an analogous family for $\GL_n$ where $n$ is an odd prime. To the author's knowledge, this is the first murmuration theorem for an automorphic family on a group of higher rank.\footnote{In \cite{LDMurmsTF} the family $\Sym^2 f$ of symmetric squares (which naturally live on $\GL_3$) of modular forms is considered, but these really arise from $\GL_2$.} 

For a finite family $\FF$ and a prime $P$ at which all elements are unramified, murmurations concern correlations between root numbers and Hecke traces in families of automorphic representations, which are roughly of the form \begin{align*}
    \frac{\displaystyle\sum_{\pi\in\FF}{\overline{\epsi(\pi)}}\sqrt P\lambda_P(\pi)}{\displaystyle\sum_{\pi\in\FF}1}.
\end{align*}
Here $\lambda_P(\pi)$ denotes the trace of the Satake parameter of $\pi_P$ and $\epsi(\pi)$ the global root number. In Sarnak's formulation \cite{SarLetter}, there is an additional smooth weight in the conductor. In our case we are able to obtain the asymptotics for individual conductors. However, we will have an additional smooth spectral weight term depending on the archimedean component of $\pi$ due to the non-discreteness of the spectrum of $\PGL_n(\R)$. 

An important feature of murmurations is that these averages are expected to be well-approximated by a function, called the \textit{murmuration density}, of the ratio $P/X\in\R$, where $X$ denotes the conductor of the family $\FF$. But in general, an additional averaging over the prime $P$ appears to be necessary in order for the error term to tend to $0$ as $X\to\infty$. For example the murmuration results in \cite{TomMDAMM,BKLMYMurms,BBLLDMurms,BLLDSHZMurms} involve prime averaging, whereas the result in \cite{ZubM} does not. In this paper we observe that if we take also the nonarchimedean properties of $P/X$ into consideration, i.e.\ if we view $P/X$ as an element of a certain adelic space $\XX_S$, then the average is well approximated by a continuous function, which we call the \textit{adelic murmuration density}, on $\XX_S$ and the error term goes to $0$ without any need for prime averaging. This is the content of \cref{theorem:pointwise_murmuration}. The usual murmuration density that appears in the asymptotic of the prime-averaged sum can then be recovered by integrating the adelic density over the nonarchimedean components, which will be done in \cref{theorem:avg_murmuration,theorem:avg_density}. 

We also determine the asymptotic behaviour of the prime-averaged murmuration density as $t = P/X\to\infty$. In particular, its leading term, which is analogous to the ``universal murmuration function'' in \cite{ZubM}, is independent of the archimedean test function.

\section{Statements of Results}\label{section:results}
In order to state our results we first need to introduce a little bit of notation. Except in \cref{section:GL2}, let $n$ be an odd prime and $S$ a finite non-empty set of primes. We assume that $n\notin S$ and set $N = \prod_{p\in S} p$. We will freely identify functions and representations of $\PGL_n$ with functions and representations on $\GL_n$ via pullback. For $a=(a_p)_{p\in S}$ with integers $a_p>n$, let $\FF_{a, S}$ denote the set of cuspidal automorphic representations $\pi$ of $\GL_n (\A_\Q)$ such that 
\begin{itemize}
    \item $\pi$ has trivial central character,
    \item $\pi_\infty$ is $\gO(n)$-spherical,
    \item $\pi_q$ is unramified for primes $q\notin S$, 
    \item $\pi_p$ is supercuspidal and $a(\pi_p)=a_p$ for every $p\in S$, where $a(\pi_p)$ denotes the conductor exponent of the local component.
\end{itemize}
Let $X_a = \prod_{p\in S}p^{a_p}$. This is the global conductor of any $\pi\in\FF_{a,S}$.

For $\pi\in\FF_{a,S}$ and a prime $P\notin S$, let $\lambda_P(\pi)$ denote the trace of the Satake parameter of $\pi_P$; it is the coefficient of $P^{-s}$ in the standard $L$-function of $\pi$. In our murmuration results we will renormalize $\lambda_P(\pi)$ by $\sqrt P$. The root number of $\pi$ is denoted $\epsi(\pi) := \epsi(1/2, \pi)$.

Let $f\in C_c^\infty(\PGL_n(\R) // \gO(n))$ be any fixed compactly supported $\gO(n)$-biinvariant smooth function with $f(1)\ne0$. For any irreducible admissible representation $\pi_\infty$ of $\PGL_n(\R)$, denote by $h_f(\pi_\infty)$ the trace of $f$ on $\pi_\infty$.

We define the murmuration average \begin{align*}
    \AA_f(a, P) := \frac{\displaystyle\sum_{\pi\in\FF_{a,S}}h_f(\pi_\infty)\overline{\epsi(\pi)}\sqrt P\lambda_P(\pi)}{\displaystyle\sum_{\pi\in\FF_{a,S}}h_f(\pi_\infty)}.
\end{align*}
It will be shown in \cref{theorem:denominator_trace} that the denominator is nonzero for large enough $X_a$. Since the representations in our family need not be self-dual, their root numbers need not be $\pm1$. The choice of weighting by $\overline{\epsi(\pi)} = {\epsi(\pi)}^{-1}$ is motivated by the functional equation, as suggested in \cite[p.~10]{SawSutMECH}. It would be interesting to investigate analogous averages weighted by other powers of the root number, possibly with different $P$-power scaling. For $\Re s>1$ let \begin{align*}
    \zeta^S(s) &= \prod_{q\notin S}(1-q^{-s})^{-1} = \zeta(s)\prod_{p\in S}(1-p^{-s}),\\
    B_{f} &= \Bigg[\varphi(N)f(1)\prod_{j=2}^n\zeta^S(j)\Bigg]^{-1}.
\end{align*}
For $d\geq1$ and $r\in\Z$, let \begin{align*}
    c_d(r) = \sum_{x\in (\Z/d\Z)^\times}\exp(2\pi ixr/d)
\end{align*}
denote the Ramanujan sum. We will only need it for squarefree $d$, in which case \begin{align*}
    c_d(r) = \prod_{p\mid d}(p\one_{p\mid r} - 1).
\end{align*}
We now introduce the adelic murmuration density. First, for any place $v$ of $\Q$ define a function $f_v:\GL_n(\Q_v)\to\C$ by $f_v(g)=\one_{\det g>0}f(\overline g)$ for $v = \infty$ and $f_v = \one_{\GL_n(\Z_p)}$ for $v = p$. We also set $\O_v = \R, U_v = \R^\times_{>0}$ for $v = \infty$ and $\O_v = \Z_p, U_v = \Z_p^\times$ if $v = p$. Then for each place $v$, there is a unique continuous function $\DD_v:\O_v\times U_v\to\C$ such that \begin{align*}
    \int_{\O_v\times U_v}\phi(A,C)\DD_v(A,C)\mathrm dA\mathrm d^\times C = \int_{\GL_n(\Q_v)}\phi(\tr g, \det g) f_v(g)\mathrm dg,    
\end{align*}
for every $\phi\in C_c^\infty(\O_v\times U_v)$, extended by $0$ outside $\O_v\times U_v$. Here the measures $dA, d^\times C$ are Haar measures on the respective groups, normalized as in \cref{section:measures}. In other words, $\DD_v(A,C)$ is the density of the pushforward of $f_v(g)\mathrm dg$ on $\GL_n(\Q_v)$ under the map $(\tr g, \det g)$. For $v = p$ we will extend $\DD_p$ to $\Z_p\times \Z_p$ by setting $\DD_p(A,C) = 1$ whenever $C\in p\Z_p$. We will define the functions $\DD_v$ slightly differently in \cref{section:local_density}, but show in \cref{lemma:DAC_density} the equivalence of these definitions. For $(A,C)\in \Z_p\times\Z_p^\times$, the value $\DD_p(A,C)$ admits the following description: \begin{align*}
    \DD_p(A, C) = \lim_{h\to\infty}p^h\frac{\#\{g\in \GL_n(\Z/p^h\Z)\mid \tr g = A \bmod p^h,\, \det g = C\bmod p^h\}}{\#\SL_n(\Z/p^h\Z)}.
\end{align*}
One can also give a similar formula for $\DD_\infty(A,C)$. In \cref{lemma:DAC_computation} we will compute $\DD_p(A,C)$ more concretely in special cases. For any prime $p\ne n$ we will define a function $\WW_p : \Q_p^\times / (\Q_p^\times)^n\to\R$ as follows: For $c\in\F_p^\times$ let $\rho_p(c)$ denote the probability that a uniformly chosen monic polynomial of degree $n$ over $\F_p$ with trace coefficient $0$ and constant coefficient $-c$ is irreducible. Let $\overline\rho_p = \frac{1-p^{1-n}}{n(1-p^{-1})}$ be the mean of $\rho_p$ over $\F_p^\times$. Then set\begin{align*}
    \WW_p(x) = \begin{cases}
        \frac{\rho_p(p^{-v_p(x)}x\bmod p)}{\overline\rho_p}&\text{if $v_p(x)\equiv0\bmod n$},\\
        1&\text{otherwise}.
    \end{cases}
\end{align*}
This is well-defined by \cref{lemma:rhop_scale_invariance}. Let \begin{align*}
    \XX_S^\infty &= \prod_{p\in S}\big(\Q_p^\times / (\Q_p^\times)^n\big)\times\prod_{q\notin S}\Z_q,\\
    (\XX_S^\infty)^\times &= \prod_{p\in S}\big(\Q_p^\times / (\Q_p^\times)^n\big)\times\prod_{q\notin S}\Z_q^\times,\\
    \XX_S &= \R_{>0}\times\XX_S^\infty.
\end{align*}
Equip these spaces with the product topology and view $\Z[1/N]_{>0}$ embedded diagonally in $\XX_S$. For $y\in\XX_S$ and a place $v$ of $\Q$, denote by $y_v$ the coordinate of $y$ in the $v$-adic place, and define \begin{align*}
    \MM_f^{\mathrm{adelic}}(y) := B_fy_\infty^{n/2}\prod_{p\in S}\WW_p(y_p)\sum_{r\in\Z}c_N(r)\prod_{v\notin S}\DD_v(r/N, y_v).
\end{align*}
We will show that the sum over $r$ is locally finite and the product over all places $v$ of $\Q$ that are not in $S$ converges absolutely. We call this the \textit{adelic murmuration density} of the family $\bigcup_a\FF_{a,S}$. Using adelic Poisson summation it is possible to also express this in terms of hyper Kloosterman sums.

\begin{theorem}\label{theorem:pointwise_murmuration}
     Let $Y>0$. As $X_a\to\infty$, uniformly for primes $P$ with $P\notin S$ and $P/X_a\leq Y$, we have: \begin{align*}
       \AA_f(a, P) = \MM_f^{\mathrm{adelic}}(P/X_a) + o_Y(1).
    \end{align*}
    In particular, for any sequence $P_k, a_k$ with $X_{a_k}\to\infty$ and $P_k / X_{a_k}\to y\in \XX_S$, we have \begin{align*}
        \lim_{k\to\infty}\AA_f(a_k, P_k) = \MM_f^{\mathrm{adelic}}(y) .
    \end{align*}
\end{theorem}
Call $E\times U\subset \XX_S$ an \textit{adelic rectangle} if $E\subset\R_{>0}$ is a bounded interval of positive length and $U$ is any nonempty compact open subset of $\XX_S^\infty$. Let $\mu_a$ denote the pushforward of Haar probability measure on $\what\Z^\times$ to $\XX_S^\infty$ under $u\mapsto u/X_a$. Note that it only depends on the residue class of $a$ modulo $n$. The next theorem follows essentially from \cref{theorem:pointwise_murmuration} via equidistribution of prime numbers in $\XX_S^\infty$ with respect to $\mu_a$.
\begin{theorem}\label{theorem:avg_murmuration}
    Let $E\times U$ be an adelic rectangle. As $X_a\to\infty$ runs through conductors with $\mu_a(U)>0$, we have \begin{align*}
        \frac{\displaystyle\sum_{\substack{P/X_a\in E\times U\\\text{$P$ prime, $P\notin S$}}} \AA_f(a, P)}{\displaystyle\sum_{\substack{P/X_a\in E\times U\\\text{$P$ prime, $P\notin S$}}}1} =\frac1{\abs E\mu_a(U)}\int_{E\times U}\MM_f^{\mathrm{adelic}}(t, u)\mathrm d\mu_a(u)\mathrm dt +o_{E, U}(1).
    \end{align*}
    In particular, if $X_{a_k}\to\infty$ with $a_k\bmod n$ independent of $k$ and $\mu_{a_k}(U)>0$, the integral average on the right side will be independent of $k$, and we have convergence of the left side as $k\to\infty$.
\end{theorem}
In the case of $U = \XX_S^\infty$ we will explicitly compute the nonarchimedean average and study it. Let
\begin{align*}
    \MM_f(t) := \int_{(\XX_S^\infty)^\times}\MM_f^{\mathrm{adelic}}(t, u)\mathrm du,
\end{align*}
where $\mathrm du$ is Haar probability measure on $(\XX_S^\infty)^\times$.
\begin{theorem}\label{theorem:avg_density}
    For any $a\in\Z_{>n}^S$ and $t>0$ we have \begin{align*}
        \MM_f(t) = \int_{\XX_S^\infty}\MM_f^{\mathrm{adelic}}(t, u)\mathrm d\mu_a(u) = B_{f}\sum_{r\in \Z}c_N(r)C_{r}t^{n/2}\DD_\infty(r/N, t),
    \end{align*}
    where
    \begin{align*}
        C_{r} = \prod_{q\notin S} \left(1-\frac{c_q(r)}{\prod_{j=1}^n(q^j-1)}\right).
    \end{align*}
\end{theorem}
\begin{figure}[htbp]
  \centering
  \includegraphics[width=\linewidth]{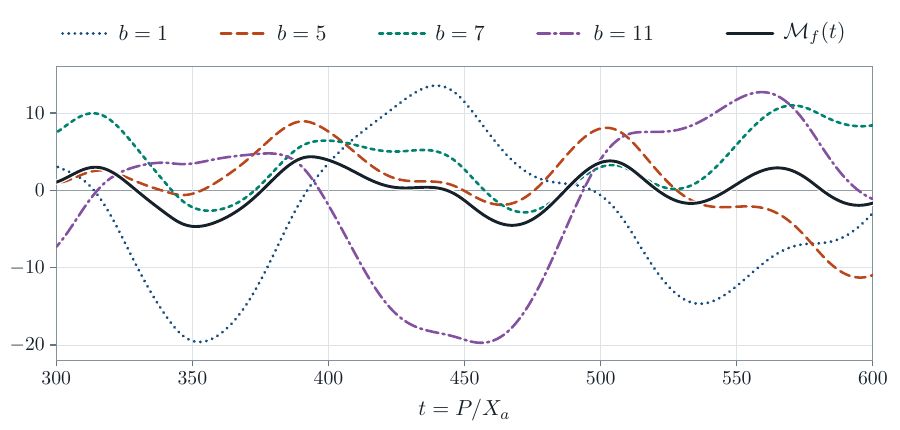}
  \caption{For $n = 3$ and $S = \{7\}$ the solid curve is $\MM_f(t)$. The other curves are the averages of $\MM_f^{\mathrm{adelic}}$ over $U_b = \{u\in (\XX_S^\infty)^\times:u\equiv b\bmod 12\}$. For $g\in \SL_3(\R)$ put $s = \tr(g^Tg)-3$. We take $f(g) = \one_{s<2}\exp(-s/(2-s))$.}
  \label{fig:murmuration-residues}
\end{figure}
Next we show that we may also allow shrinking $E$ as $X_a\to\infty$. In particular, this shows that $\MM_f$ is the classical murmuration density in the sense of \cite{SarLetter} with murmuration saturation exponent $\leq\frac12$:
\begin{theorem}\label{theorem:small_prime_avg}
    Fix $Y>0$, $\frac12<\gamma<1$, and let $H$ be a parameter depending on $X_a$ with $X_a^\gamma\leq H = o(X_a)$. Then uniformly in $t\in\R_{>0}$ with $t\leq Y$, as $X_a\to\infty$, we have \begin{align*}
        \frac{\displaystyle\sum_{\substack{X_at\leq P\leq X_at+H\\\text{$P$ prime, $P\notin S$}}}\AA_f(a,P)}{\displaystyle\sum_{\substack{X_at\leq P\leq X_at+H\\\text{$P$ prime, $P\notin S$}}}1} =\MM_f(t) + o_{Y,\gamma}(1).
    \end{align*}
\end{theorem}
Let 
\begin{align*}
    Q_d = \prod_{p\mid d}\prod_{j = 1}^n (1 - p^{-j}),
\end{align*} and
\begin{align*}
    \GG(x) = \sum_{\substack{d\geq 1\\ (d,N) = 1}}\frac{\mu(d)}{d^{(n+1)/2}Q_d}\sum_{\substack{k\geq1\\(k,Nd) = 1}}\frac{\cos\left(\frac{2\pi nkx}{d} + \frac{\pi(n-1)}{4}\right)}{k^{(n^2-1)/2}}.
\end{align*}
Note that $\GG$ depends only on $S$ and $n$, and that if we set $n = 2$, then it has the same shape as the ``universal murmuration function'' in \cite[Theorem 3]{ZubM} (after factoring out $d^2$ of her Euler product term $Q(d)$).
\begin{theorem}\label{theorem:avg_density_asymptotic}
    We have \begin{align*}
        \MM_f(t) = \frac{2N}{\sqrt n\varphi(N)\prod_{j=2}^n\zeta^S(j)}t^{1/(2n)}\GG(t^{1/n}) + O_{f, S, n}(t^{-1/(2n)}\log t).
    \end{align*}
\end{theorem}
We also obtain the following analogue of \cite[Corollary 4]{ZubM}:
\begin{corollary}\label{corollary:sign_change}
    Assume that $f$ is real-valued. For sufficiently large $x$, the function $\MM_f(x^{n})$ changes sign on every interval of length $1/n$.    
\end{corollary}

\begin{figure}[htbp]
  \centering
  \includegraphics[width=\linewidth]{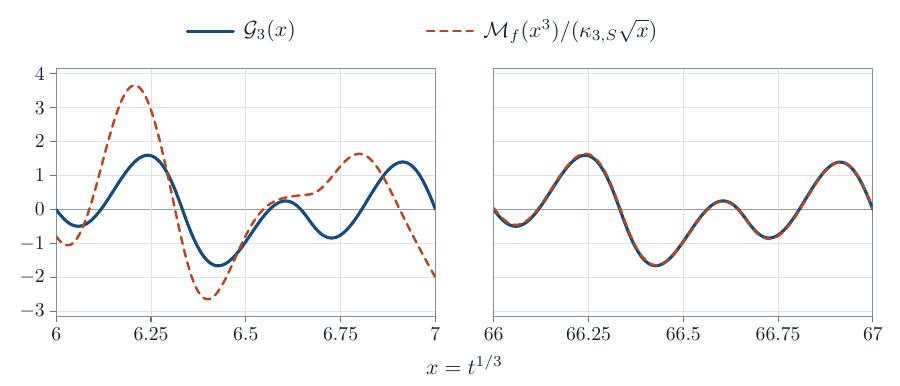}
  \caption{With $S$ and $f$ as in \cref{fig:murmuration-residues}, we compare $\GG_3(x)$ with $\MM_f(x^3)/(\kappa_{3,S}\sqrt x)$. Here $\kappa_{3,S}$ is the leading constant in \cref{theorem:avg_density_asymptotic}.}
  \label{fig:murmuration-asymptotic}
\end{figure}
\begin{figure}[htbp]
  \centering
  \includegraphics[width=\linewidth]{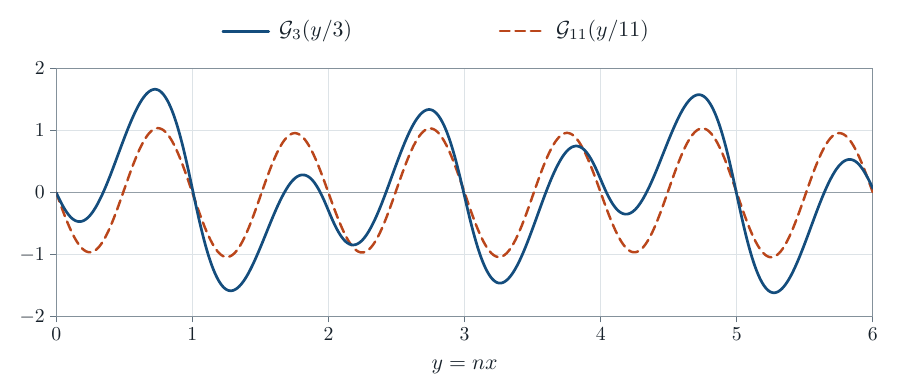}
  \caption{The universal functions in degrees $n=3$ and $n=11$ for $S=\{7\}$.}
  \label{fig:murmuration-universal}
\end{figure}

We will first prove \cref{theorem:pointwise_murmuration}. The strategy is analogous to \cite{BKLMYMurms,TomMDAMM}. In \cref{section:trace_formula} we first derive relatively explicit trace formulas for the numerator and denominator of $\AA_f(a,P)$. The formula for the numerator involves a sum of $L$-values associated to orders in number fields of degree $n$. Then we truncate these $L$-series and interchange order of summation. The main difference from the $\GL_2$ cases is that we average over the middle coefficients of the characteristic polynomial which is why we can prove a pointwise (i.e.\ without Hecke prime averaging) limit. We illustrate the difference with the $\GL_2$ case in \cref{section:GL2}. Once \cref{theorem:pointwise_murmuration} is proved, the other results follow quickly.

\begin{remark*}~
    Our proof uses GRH for Dirichlet $L$-functions (for a good error term in primes in arithmetic progressions) and for Dedekind zeta functions of number fields (for good error terms in the truncation of $L$-series). Both are as of recently known unconditionally, due to Alpöge \cite{AlpGRH} for Dirichlet $L$-functions and OpenAI \cite{OAIERH} for Dedekind zeta functions. Our applications will be in families, so it is possible that there is a more elementary argument (as in \cite{BKLMYMurms} and an updated version of \cite{TomMDAMM}).
\end{remark*}

\section{Acknowledgements}
The author thanks his advisor Sug Woo Shin for suggesting this problem and for many helpful conversations.

The text in this paper was entirely written by the author. The general ideas and strategy are also due to the author. ChatGPT has accelerated the research by assisting with computations, the development and verification of proofs, and proofreading. In particular, ChatGPT provided the numerical arguments in the proof of \cref{corollary:sign_change} and generated the code used to produce the figures.

\section{Preliminaries}
\subsection{Notation}\label{section:notation}
First, we introduce some notation. For a commutative ring $k$ we will index $k^{n-2}$ by $i=2,\dots,n-1$. This is convenient because of certain homogeneity properties that will arise for the vectors we will consider. For $w = (A,b,C)\in k\times k^{n-2}\times k$ with $b = (b_i)_{2\leq i<n}$, write \begin{align*}
    F_w = F_{A,b,C} = t^n - \sum_{i=1}^{n}w_it^{n-i} = t^n - At^{n-1} - \sum_{i=2}^{n-1}b_it^{n-i}-C\in k[t].
\end{align*}
Let $\gamma_w=\gamma_{A,b,C}\in M_n(k)$ be the companion matrix of $F_w$ and put $R_w = R_{A,b,C} = k[t]/(F_{A,b,C})$. We write $\disc R$, $\disc L$ and $\disc F$ for the discriminants of an order $R$, a number field $L$ and a polynomial $F$, respectively. For any prime $p$ we put $R_p = R\otimes_\Z\Z_p$ and $L_p = L\otimes_\Q\Q_p$.

Let $F$ be either $\R$ or a finite extension of $\Q_p$. For a regular semisimple element $\gamma\in\GL_n(F)$, denote by $G_\gamma(F)$ its centralizer in $\GL_n(F)$. For a function $\phi$ on $\GL_n(F)$, we write \begin{align*}
    O_\gamma(\phi) = \int_{ G_\gamma(F)\backslash\GL_n(F)}\phi(g^{-1}\gamma g)\mathrm dg,
\end{align*}
whenever the integral converges, with measures normalized as in \cref{section:measures}. For $x=(u,v)\in \R\times \R^{n-2}$ set $\Delta(x) = \disc F_{(x,1)}$. For $f\in C_c^\infty(\PGL_n(\R))$ put \begin{align*}
    \theta_f(x) &= \begin{cases*}
        \abs{\Delta(x)}^{1/2}O_{\gamma_{(x, 1)}}(f)&if $\Delta(x)\ne0$,\\
        0&if $\Delta(x)=0$.
    \end{cases*}
\end{align*}
Then define the function $I_f$ on $\R$ by \begin{align*}
    I_f(u) = \int_{\R^{n-2}}\theta_f(u, v)\mathrm dv.
\end{align*}
For any tuple $y = (y_p)_{p\in S}\in\R^S$, define $N^y = \prod_{p\mid N}p^{y_p}$. To the vector of conductor exponents $a = (a_p)_{p\in S}$ we associate the two vectors $m, e$ defined by $a_p = n(m_p+1) - e_p$ with $m_p\in\Z_{\geq1}$ and $e_p\in \{0,\dots,n-1\}$. For $i=2,\dots,n-1$ let $B_i = N^{\lceil ie/n\rceil}$ where the ceiling is taken componentwise. For $s\in\Z^{n-2}$ we write $Bs = (B_is_i)_{2\leq i<n}$. We also partition $S$ (depending on $a$) into \begin{align*}
    S_0 = \{p\in S : e_p = 0\},\qquad S_+ = S\setminus S_0.
\end{align*}
Fix a prime $P$ not dividing $N$. Then for $r\in \Z,s\in\Z^{n-2}$ let \begin{align*}
    x_{r,s}^P = \left(\frac{N^mr}{(N^eP)^{1/n}}, \left(\frac{B_is_i}{(N^eP)^{i/n}}\right)_{2\leq i<n}\right).
\end{align*}
Note that this depends on $a$.

For an order $R$ of a number field $L$, we define Yun's zeta function $J_R(s)$ as in \cite{YunOIDZF} by \begin{align*}
    J_R(s) = \sum_{d=1}^\infty\frac{j_R(d)}{d^s},
\end{align*}
where $j_R(d)$ is the number of $R$-submodules of $R^\vee=\Hom_\Z(R,\Z)$ of index $d$. In our applications all orders are monogenic, in which case $R^\vee\cong R$ as $R$-modules and this reduces to a count of ideals in $R$. $J_R(s)$ has an Euler product $J_R(s) = \prod_p J_{R_p}(s)$ where $J_{R_p}(s)=\sum_{h=0}^\infty \frac{j_{R_p}(p^{h})}{p^{sh}}$. Here $j_{R_p}(p^h) = j_R(p^h)$ is the number of index $p^h$ $R_p$-submodules of $(R_p)^\vee = \Hom_{\Z_p}(R_p,\Z_p)$. We will also introduce the modified Euler factor \begin{align*}
    \wtilde J_{R_p}(s) = [\O_{L_p} : R_p]^s\frac{J_{R_p}(s)}{\zeta_{L_p}(s)}.
\end{align*}
Let $L_R(s) = \frac{J_R(s)}{\zeta(s)}$ and $L_{R, p}(s) = (1-p^{-s})J_{R_p}(s)$. Note that $\zeta(s)$ cancels out the pole of $J_R(s)$ at $s=1$, so $L_R(s)$ is regular at $s=1$ and we write $L_R(1)$ for its value. For any finite set of primes $T$ let $L^T_R = L_R\prod_{p\in T}L_{R,p}^{-1}$. 

\subsection{Normalization of Measures}\label{section:measures}
For the proofs of the formulas we use the adelic trace formulas, which require integration over a number of different groups. Thus, we normalize the Haar measures here. The presentation is modeled on the normalization table in \cite{FinLapASTF}. In the table, $p$ denotes a prime number and $v$ any place of $\Q$.
\begin{center}
    \renewcommand{\arraystretch}{1.25}
    \begin{longtable}{l | p{20em}}
        Group & Measure normalization\\
        \midrule
        discrete & counting measure\\
        $\R$ &\text{Lebesgue measure}\\
        $\R^\times,\R_{>0}$ & $\frac{\mathrm d^{\mathrm{Leb}}x}{\abs x}$\\
        $\C^\times$ & $\frac{2\mathrm dx\mathrm dy}{x^2+y^2}$\\
        $L$ with $L/\Q_p$ finite \'etale algebra & $\vol(\O_L)=1$\\
        $L^\times$ with $L/\Q_p$ finite \'etale algebra & $\vol(\O_L^\times)=1$\\
        $\GL_n(L)$ with $L/\Q_p$ a finite extension & $\vol(\GL_n(\O_L))=1$\\
        $Z(F)\subset\GL_n(F)$ & \text{through $F^\times\ni x\mapsto x\cdot\id$}\\
        $\gO_n(\R)$ & $\vol(\gO_n(\R))=1$\\
        $\GL_n(\R)$ & $\abs{\det (X_{ij})_{ij}}^{-n}\prod_{i,j}{\mathrm dX_{ij}}$\\
        $G_\gamma(\R) = \R[\gamma]^\times\subset \GL_n(\R)$ torus & with product measure under $\R[\gamma]\cong\R^{r}\times\C^{s}$\\
        adelic group & restricted direct product measure
    \end{longtable}
\end{center}
For any group that is not listed here the measure is chosen to be compatible with quotients, e.g.\ for $\PGL_n(\Q_v)=\GL_n(\Q_v)/Z(\Q_v)$ the measure is chosen to be the quotient measure. Also for any number field $K$, $\A_K^{\times, 1}$ has measure so that the quotient measure on $\A^\times_K/ \A_K^{\times, 1}\cong \R_{>0}$ (under $\abs\cdot$) is the one defined above.

\section{Trace Formula}\label{section:trace_formula}
We keep the notation from \cref{section:notation} and fix a prime $P\notin S$. The goal of this section is to prove the following results:
\begin{theorem}\label{theorem:numerator_trace}
    We have \begin{align*}
    \sum_{\pi\in\FF_{a, S}}h_f(\pi_\infty)\overline{\epsi(\pi)}\lambda_P(\pi) &= \frac{n\sqrt {X_a}}{N}\sideset{}{^{*}}\sum_{r\in \Z, s\in\Z^{n-2}}c_N(r)\theta_f(x_{r,s}^P)L^{S}_{R_{N^mr, Bs, N^eP}}(1),
\end{align*}
where the sum $\sum^*$ runs over those $r,s$ for which $F_{N^mr, Bs, N^eP}$ is irreducible modulo every $p\in S_0$.
\end{theorem}
Let $V = \vol(\PGL_n(\Q)\lquot\PGL_n(\A_\Q)) = n\prod_{j=2}^n\zeta(j)$.
\begin{theorem}\label{theorem:denominator_trace}
    We have:
    \begin{align*}
        \sum_{\pi\in \FF_{a, S}}h_f(\pi_\infty) &= (Vf(1) + E(a))C_{n,S,e}X_a^{(n+1)/2 - 1/n},
    \end{align*}
    where
    \begin{align*}
        C_{n,S,e} &= \prod_{p\in S_+}p^{-(n-3)/2-e_p/n}\prod_{p\in S_0}\frac{1-p^{1-n}}{n(1-p^{-1})}\prod_{p\in S}\prod_{j = 1}^{n}(1 - p^{-j}),\\
        E(a) &= \begin{cases}
            0&\text{$\#S\geq2$ and $\max_{p\in S}a_p$ large enough},\\
            O_{f, S, n}(p^{-\delta m_p}) & \text{for some $\delta>0$ if $S=\{p\}$.}
        \end{cases}
    \end{align*}
\end{theorem}

\subsection{Local Test Functions at Ramified Places}
Let $F/\Q_p$ be a finite extension and let $\varpi$ be a uniformizer. Recall that $n$ is assumed to be an odd prime and we assume $p\ne n$. For this paper we will only need $F = \Q_p$, but we keep it general for potential future use. Define $k_F = \O_F/\fp_F, q = \#k_F$ and $v = v_F$. In this subsection, let $\overline G = \PGL_n(F)$ and $G = \GL_n(F)$. Throughout this section, all measures, unless otherwise noted, are multiplicative Haar measures, normalized as in \cref{section:measures}. Let \begin{align*}
    z = \begin{pmatrix}
        0&1&\cdots&0\\
        \vdots&&\ddots&\\
        0&0&\cdots&1\\
        \varpi&0&\cdots&0
    \end{pmatrix}.
\end{align*}
Let $I\subset \GL_n(\O_F)$ be the standard Iwahori subgroup, the group of matrices reducing to an upper triangular matrix modulo $\varpi$. Note that $z$ normalizes $I$ and set $\wtilde I = \langle z\rangle I$. Also note that $z^n = \varpi\id$, so $\wtilde I$ is compact modulo its center.
We will freely identify representations of $\overline G$ with representations of $G$ with trivial central character. Denote by $Z$ the center of $G$. Let $K = \GL_n(\O_F), K_0:=K$ and $K_j = 1+\varpi^jM_n(\O_F)$ for $j\geq1$. For any subgroup $H\subset G$ we denote by $\overline H$ its image in $\overline G$.

Let $\psi$ denote an additive character on $F$ of conductor $1$, i.e.\ trivial on $\fp_F$, but not on $\O_F$. For $g\in \GL_n(F)$ let $\nu(g) = v_F(\det g)$.

The goal of this section is to construct a function on $\overline G$ that picks out the supercuspidal representations of the right conductor and that in addition has trace $\overline{\epsi(1/2, \pi,\psi)}$ on them:
\begin{theorem}\label{theorem:local_testfunction}
    For any integer $a>n$ there is a function $\Psi_a\in C_c^\infty(\overline G)$ with the following properties:
    \begin{enumerate}[(a)]
        \item For any unitary irreducible admissible representation $\pi$ of $\overline G$, \begin{align*}
        \tr\pi(\Psi_a) = \begin{cases}
            \overline{\epsi(\frac12, \pi, \psi)} & \text{if $\pi$ is supercuspidal and $a(\pi)=a$,}\\
            0 & \text{otherwise.}
        \end{cases}
        \end{align*}
        \item $\Psi_a$ is a finite linear combination of matrix coefficients of supercuspidal representations.
        \item If $g\in G$ is such that $\Psi_a(g)\ne0$, then the characteristic polynomial of $g$ is irreducible.
        \item Let $c_v(r) = q\one_{v(r)>0}-1$. Let $\gamma\in G$ be regular elliptic. Then the orbital integral $O_\gamma(\Psi_a) =0$ unless $\nu(\gamma)\equiv -a\bmod n$ and $nv_F(\tr\gamma)\geq \nu(\gamma) + a - n$. If these conditions hold, then\begin{align*}
            O_\gamma(\Psi_a) =\begin{cases}
                q^{(a-n-1)/2}c_v(\tr(\gamma)\varpi^{-(\nu(\gamma)+a-n)/n}) & \text{if $(a,n)=1$},\\
                \frac{q^{a/2}(1-q^{-n})}{q-1}c_v(\tr(\gamma)\varpi^{-(\nu(\gamma)+a-n)/n})&\text{$n\mid a$ and $\det(T\id-\varpi^{-\nu(\gamma)/n}\gamma)$ irreducible mod $\varpi$},\\
                0&\text{otherwise.}
            \end{cases}
        \end{align*}
    \end{enumerate}
\end{theorem}

We will also need a test function whose trace is $1$ on the right supercuspidals and vanishes otherwise.

\begin{theorem}\label{theorem:local_testfunction_count}
    For any integer $a>n$ there is a function $\Psi_a^0\in C_c^\infty(\overline G)$ with the following properties:
    \begin{enumerate}[(a)]
        \item For any unitary irreducible admissible representation $\pi$ of $\overline G$, \begin{align*}
        \tr\pi(\Psi_a^0) = \begin{cases}
            1& \text{if $\pi$ is supercuspidal and $a(\pi)=a$,}\\
            0 & \text{otherwise.}
        \end{cases}
        \end{align*}
        \item $\Psi^0_a$ is a finite linear combination of matrix coefficients of supercuspidal representations.
        \item The value at the identity is \begin{align*}
            \Psi^0_a(1) = \begin{cases}
                q^{(n+1)(a-n+1)/2-\lfloor a/n\rfloor}(1-q^{-n})\prod_{j=1}^{n-1}(q^j-1) & \text{if $(a,n)=1$},\\
                \frac{q^{(a/n-2)(n-1)(n+2)/2}(q^{n-1}-1)}{n(q-1)}\prod_{j=0}^{n-1}(q^n-q^j)& \text{if $n\mid a$}.
            \end{cases}
        \end{align*}
        \item There exist compact open subgroups $U_1,\dots,U_h\subset \overline K_{\lfloor\frac an\rfloor-1}$ and coefficients $c_1,\dots,c_h$ with $\sum_{i=1}^h \abs{c_i}\leq 3^n$ such that \begin{align*}
            \frac{\Psi_a^0}{\Psi_a^0(1)} = \sum_{i=1}^hc_i\one_{U_i}.
        \end{align*}
    \end{enumerate}
\end{theorem}
In fact, we will explicitly construct both functions $\Psi^{\vphantom{0}}_a, \Psi^0_a$. The key for the root number function is to consider the Godement--Jacquet approach to the local zeta integral and functional equation. 

To apply the local functional equation, we recall the local Godement--Jacquet zeta integral:  Let $\pi$ be an irreducible admissible representation of $\GL_n(F)$. For a matrix coefficient $\beta$ of $\pi$ and $\Phi\in C_c^\infty(M_{n}(F))$, we define \begin{align*}
    Z(s, \Phi, \beta) = \int_{\GL_n(F)}\Phi(g)\beta(g)\abs{\det g}^{s + \frac{n-1}{2}}\mathrm dg.
\end{align*}
This converges for $\Re s$ sufficiently large. Put $\wcheck\beta(g) = \beta(g^{-1})$ and let $\what \Phi$ denote the Fourier transform of $\Phi$, defined as \begin{align}
    \what \Phi(\xi) = \int_{M_{n}(F)}\Phi(x)\psi(\tr(x\xi))\mathrm d^+x.
\end{align}
Here $d^+x$ is the Haar measure on $M_{n}(F)$ that gives $M_{n}(\O_F)$ measure $q^{n^2/2}$.
\begin{theorem}[{\cite[Theorem 3.3]{GodJacQFSA}}]\label{theorem:local_functional_equation}
    Let $\pi$ be an irreducible admissible representation of $\GL_n(F)$. Let $\beta$ be a matrix-coefficient of $\pi$ and $\Phi\in C_c^\infty(M_{n}(F))$. Then \begin{align*}
        \frac{Z(1 -s, \what\Phi, \wcheck \beta)}{L(1-s,  \pi^\vee)} = \epsi(s, \pi, \psi)\frac{Z(s, \Phi, \beta)}{L(s,\pi)}.
    \end{align*}
\end{theorem}

For an integer $a$ define $T_a:\overline G\to\C$ by \begin{align*}
    T_a(gF^\times)=\begin{cases}
        \int_{\O_F^\times}\psi(u\varpi_F^{(n-a-\nu(g))/n}\tr(g))\mathrm du&\text{if $a\equiv -\nu(g)\bmod n$},\\
        0&\text{if $a\not\equiv -\nu(g)\bmod n$}.
    \end{cases}
\end{align*}
We normalize this by \begin{align*}
    \Phi_{a} = q^{na/2}\prod_{i=1}^n(1-q^{-i})T_a.
\end{align*}

\begin{lemma}\label{lemma:Phi_root_number}
    Let $\pi$ be a supercuspidal unitary representation of $\overline G$ and $\beta$ a matrix coefficient of $\pi$. Then \begin{align*}
        \int_{\overline G}\Phi_a(g)\beta(g)\mathrm dg = \begin{cases}
            \overline{\epsi(\frac12, \pi, \psi)}\beta(1)&\text{if $a(\pi)=a$},\\
            0&\text{if $a(\pi)\ne a$.}
        \end{cases}
    \end{align*}
\end{lemma}
\begin{proof}
    Let $\beta^*(g) = \overline{\beta(g^{-1})}$, which is another matrix coefficient. Take $m$ large enough so that $\beta^*$ is $K_m$-biinvariant and take $\Phi = (\vol K_m)^{-1}\one_{K_m}$. Then we have $Z(s, \Phi, \beta^*) = \beta^*(1)$. Since supercuspidal representations have trivial $L$-factors, by \cref{theorem:local_functional_equation} we have \begin{align*}
        Z(1-s, \what \Phi, \wcheck \beta^*) = \epsi(s, \pi, \psi)\beta^*(1).
    \end{align*}
    Now note that \begin{align*}
        \what\Phi(\xi) = (\vol K_m)^{-1} \psi(\tr\xi)\what{\one}_{\varpi^m M_n(\O_F)}(\xi) = \frac{\vol_{d^+x}( \varpi^mM_n(\O_F))}{\vol K_m}\psi(\tr\xi)\one_{\varpi^{1-m} M_n(\O_F)}(\xi).
    \end{align*}
    Let $X = q^{s-\frac12}$ and $b = \frac{\vol_{d^+x}( \varpi^mM_n(\O_F))}{\vol K_m}$. For $j\in \Z$ write $G_j = \{g\in G\mid \nu(g)=j\}$. Then\begin{align*}
        Z(1-s, \what \Phi, \wcheck \beta^*) &= \int_{\GL_n(F)}\what\Phi(g)\beta^*(g^{-1})\abs{\det g}^{1-s + \frac{n-1}{2}}\mathrm dg\\
        &= b\sum_{j\in\Z}q^{-nj/2}X^j\int_{G_j}\psi(\tr g)\one_{\varpi^{1-m} M_n(\O_F)}(g)\beta^*(g^{-1})\mathrm dg.
    \end{align*}
    Now let $j = n-a$ and assume that $m$ is chosen large enough so that $\supp(\wcheck \beta^*)\cap G_j\subset \varpi ^{1-m}M_n(\O_F)$. Note that \begin{align*}
        \int_{F^\times}\one_{\nu(tg) = n-a} \psi(t\tr g)\mathrm dt = T_a(gF^\times).
    \end{align*}
    Therefore, \begin{align*}
        \int_{G_{n-a}}\psi(\tr g)\one_{\varpi^{1-m} M_n(\O_F)}(g)\beta^*(g^{-1})\mathrm dg = \int_{G_{n-a}}\psi(\tr g)\beta^*(g^{-1})\mathrm dg = \int_{\overline G}T_a(g)\beta^*(g^{-1})\mathrm dg.
    \end{align*}
    It is easy to see that $b = \vol_{\mathrm d^+x}(\GL_n(\O_F)) = q^{n^2/2}\prod_{i=1}^n(1-q^{-i})$. Hence, the coefficient of $X^{j}$ in $Z(1-s, \what \Phi, \wcheck \beta^*)$ is exactly $\int_{\overline G}\Phi_a(g)\beta^*(g^{-1})\mathrm dg$. On the other hand, we know that $\epsi(s, \pi, \psi) = \epsi(\frac12, \pi, \psi) X^{n-a(\pi)}$. Thus, comparing the coefficients of $X^{n-a}$ in the local functional equation gives the claim, noting that $\Phi_a$ is real-valued.
\end{proof}

Note that formally the lemma says that for supercuspidals $\pi$, \begin{align*}
    \pi(\Phi_a) = \begin{cases}
            \overline{\epsi(\frac12, \pi, \psi)}\id_\pi&\text{if $a(\pi)=a$},\\
            0&\text{if $a(\pi)\ne a$.}
        \end{cases}
\end{align*}
To take a trace of this and make sure that we only pick up the supercuspidals, we recall some notation and definitions from \cite{CarSRGL}. We will now consider the cases $(a,n)=1$ and $n\mid a$ separately.
\subsubsection{Proofs in the case $(a,n)=1$}
An additive character on $k^n_F$ is \textit{cuspidal} if it is nontrivial on each of the coordinate axes. Let $A_0$ denote the subalgebra of matrices in $M_n(\O_F)$ that are upper triangular modulo $\varpi$, so that $I = A_0^\times$, and set $A_j = z^jA_0$ for any $j\geq1$. Let $I_j = 1 + A_j$. The $I_j$ are normal subgroups of $\wtilde I$, and for $j\geq2$ there is an isomorphism $I_{j-1}/I_j\cong k_F^n$ given by $1+z^{j-1}X\mapsto (X_{11},\dots,X_{nn})\bmod \varpi$. A character on $I_{j-1}/I_j$ is then called \textit{cuspidal} if the corresponding character on $k_F^n$ is cuspidal. If $(j-1,n)=1$, an irreducible representation $\tau$ of $\wtilde I$ is \textit{very cuspidal} of type $j\geq2$ if $\tau$ is trivial on $I_j$ and the restriction of $\tau$ to $I_{j-1}/I_j$ is a sum of cuspidal characters. 

We also note that if $(j-1,n) = 1$, then $I_{j-1} / I_j = \overline{I_{j-1}} / \overline{I_j}$.

Let $\ell = a - n + 1$. We set $H = \wtilde I/Z$ to be the image of $\wtilde I$ in $\overline G$. Also let $J = \overline {I_{\ell-1}}, J^+ = \overline{I_\ell}$ denote the images of $I_{\ell-1}, I_\ell$ in $\overline G$ respectively.
\begin{theorem}[{\cite[Theorems 4.2, 8.1 (ii)]{CarSRGL}}]\label{theorem:supercuspidal_construction}
    If $(a,n)=1$ and $a>n$, then every supercuspidal representation of $\overline G$ with conductor exponent $a$ is of the form $\cInd_{H}^{\overline G}\tau$ for a unique (up to isomorphism) very cuspidal representation $\tau$ of $\wtilde I$, trivial on $Z$, of type $\ell$. Conversely, any such induced representation is supercuspidal of conductor exponent $a$. 

    Moreover, if $\tau$ is a very cuspidal representation of $\wtilde I$ of type $\ell$ with $(\ell-1,n)=1$, then \begin{align*}
        \dim \tau = d_\ell := (q-1)^{n-1}q^{(n-1)(\ell-2)/2}.
    \end{align*}
\end{theorem}
\begin{proof}
    For the first part see \cite[Theorems 4.2, 8.1 (ii)]{CarSRGL}. The dimension formula is in \cite[\parS 5.8]{CarSRGL}.
\end{proof}
We will now assume that $a$ is coprime to $n$ and let \begin{align}
    \Psi_a(g) = \frac{1}{d_\ell}\one_{H}(g)\Phi_a(g).
\end{align}

\begin{lemma}\label{lemma:psi_trace}
    Let $\pi$ be any irreducible unitary admissible representation of $\overline G$ and $a>n$ coprime to $n$. Then \begin{align*}
        \tr\pi(\Psi_a) = \begin{cases}
            \overline{\epsi(\frac12, \pi, \psi)} & \text{if $\pi$ is supercuspidal and $a(\pi)=a$,}\\
            0 & \text{otherwise.}
        \end{cases}
    \end{align*}
\end{lemma}
\begin{proof}
    Let $\tau$ be an irreducible admissible representation of $H$. Since $I_\ell$ is normal in $\wtilde I$, it follows that $\tau^{I_\ell}$ is either $0$ or $\tau$. It is easy to see that $\Psi_a$ is right $I_\ell$-invariant, hence if $\tau(\Psi_a)$ is non-zero, then $\tau$ is trivial on $I_\ell$. Assume that $\tau(\Psi_a)\ne0$. Let $v$ be a non-zero vector in the space of $\tau$ on which $\tau\rvert_{I_{\ell-1}}$ acts as some character $\chi$. We claim that $\chi$ is cuspidal. Then we have \begin{align*}
        \tau(\Psi_a)v = \int_H\Psi_a(g)\tau(g)v\mathrm dg = \int_H\frac{1}{\vol I_{\ell-1}}\int_{I_{\ell-1}}\Psi_a(gx)\tau(gx)v\mathrm dx\mathrm dg.
    \end{align*}
    For a $g\in H$ for which the inner integral is non-zero, choose a representative in $G$ with $g = iz^{1-\ell}$ for some $i\in I$. If we write $x = 1+z^{\ell-1}X_x$ with $X_x\in A_{0}$, then $gx = g + iX_x$, so we can write the inner integral as \begin{align*}
         \int_{I_{\ell-1}}\Psi_a(gx)\tau(gx)v\mathrm dx &= C\int_{\O_F^\times}\psi(u\tr(g))\int_{I_{\ell-1}}\psi(u\tr(iX_x))\chi(x)\mathrm dx\mathrm du \,\tau(g)v.
    \end{align*}
    Next note that if we write $y$ for the image of $x$ in $k_F^n$ (i.e.\ the diagonal of $X_x$) under the isomorphism $I_{\ell-1}/I_\ell\cong k_F^n$, then we have \begin{align*}
        \int_{I_{\ell-1}}\psi(u\tr(iX_x))\chi(x)\mathrm dx &= C' \sum_{y\in k_F^n}\psi\Big(u\sum_{j=1}^{n}i_{jj}y_j\Big)\chi(y).
    \end{align*}
    Now if $\chi$ is non-cuspidal, say trivial on the $j$-th axis, then if we sum over $y_j$ first, the sum of $\psi$ is $0$ since $\psi$ is nontrivial on $\O_F$. Hence, we obtain $\tau(\Psi_a)v=0$. If we conjugate $\chi$ by an element of $H$, then the resulting character is still non-cuspidal, hence on the $H$-subrepresentation $\pi'$ of $\tau$ generated by $v$, $\Psi_a$ acts as $0$. Since $\tau$ is irreducible as an $H$-representation, this proves the claim that if $\tau(\Psi_a)\ne0$, then any character occurring in $\tau\rvert_{I_{\ell-1}}$ is cuspidal.

    Now let $\pi$ be a unitary irreducible admissible representation of $\overline G$. It is easily seen that $\Psi_a$ is bi-$J^+$-invariant, hence $\pi(\Psi_a)$ has image in $\pi^{J^+}$. Viewing $\pi^{J^+}$ as a representation of $H/J^+$, we obtain \begin{align*}
        \tr\pi(\Psi_a) = \sum_{\sigma\in \what{H/J^+}}\dim\Hom_H(\sigma, \pi)\tr\sigma(\Psi_a).
    \end{align*}
    By what we showed before, $\tr\sigma(\Psi_a)=0$, unless $\sigma$ is very cuspidal of type $\ell$. Hence, using Frobenius reciprocity and \cref{theorem:supercuspidal_construction}, we see that $\tr\pi(\Psi_a)=0$ unless $\pi$ is supercuspidal of conductor exponent $a$, in which case $\tr\pi(\Psi_a) = \tr\tau(\Psi_a)$ for the unique $\tau$ that can contribute in the above sum.
    Fix an invariant inner product on $\pi$ and let $e_1,\dots, e_{d_\ell}$ be an orthonormal basis for the image of $\tau$ in $\pi$. Applying \cref{lemma:Phi_root_number} to the matrix coefficients $\beta_i : g\mapsto\langle \pi(g)e_i, e_i\rangle$, which are supported in $H$, we obtain \begin{align*}
        \tr\pi(\Psi_a) &= \tr\tau(\Psi_a) = \sum_{i = 1}^{d_\ell}\langle \tau(\Psi_a)e_i, e_i\rangle\\
        &=d_\ell^{-1}\sum_{i = 1}^{d_\ell}\int_H\Phi_a(g)\beta_i(g)\mathrm dg\\
        &=d_\ell^{-1}\sum_{i = 1}^{d_\ell}\overline{\epsi(1/2, \pi, \psi)}\beta_i(1) = \overline{\epsi(1/2, \pi, \psi)}.
    \end{align*}
\end{proof}
This proves (a) of \cref{theorem:local_testfunction}. 

For part (b) note that since $\Psi_a$ is supported in $H$, it is a finite linear combination of matrix coefficients of irreducible representations of $H$. From the proof of \cref{lemma:psi_trace}, we see that only the very cuspidal representations of type $\ell$ contribute. Since the matrix coefficients of these representations are also matrix coefficients of their compact inductions to $\overline G$, part (b) follows.

For part (c), suppose that $g\in G$ is such that $\Psi_a(g)\ne0$. Then $g\in \wtilde I$, and we may in fact assume that $g$ is of the form $iz^j$ with $i\in I$ and $j \equiv - a\bmod n$. We have $g^n\in \varpi^j I$. Since elements in $I$ are upper triangular modulo $\varpi$, every eigenvalue of $g$ has valuation $j/n$. Since $(j,n)=1$ and $n$ is prime, it is easily seen that this implies that the characteristic polynomial of $g$ is irreducible. Note we obtain also that the extension obtained by adjoining any eigenvalue is totally ramified.

Finally, for part (d), let $\gamma\in G$ be regular elliptic. The centralizer $G_\gamma$ is the torus associated to the degree $n$ extension $L:=F(\gamma)\subset M_n(F)$. We have \begin{align*}
    O_\gamma(\one_H T_a) =T_a(\gamma)O_\gamma(\one_H).
\end{align*}
Let $j = \nu(\gamma)$. By definition, if $j\not\equiv-a\bmod n$, then $T_a(\gamma)=0$. Therefore, assume $j\equiv-a\bmod n$ and let $m = (j + a - n)/n$. In this case $L/F$ is fully ramified. Then the non-zero fractional ideals $L_i = \varpi_L^i\O_L$ with $i\in \Z$ form a lattice chain in $L\cong F^n$ with $\varpi L_i = L_{i + n}$ and $\dim_{k_F}L_i/L_{i+1} = 1$. It follows from the uniqueness discussed in \cite[2.2]{CarSRGL} that this implies that after conjugation we may assume $L^\times\subset\wtilde I$ and $\gamma\in z^jI$. Then \cite[Proposition 3.4]{CarSRGL} shows that $\{g\in G : g^{-1}\gamma g\in \wtilde I\} = \wtilde I$. Moreover, it is easily seen that $\wtilde I = L^\times I$ and $L^\times \cap I = \O_L^\times$, so that $O_\gamma(\one_H) = \vol(L^\times\backslash \wtilde I) = \vol(I)$.
Next we compute $T_a(\gamma)$. It is easily seen that for $t\in F$, \begin{align*}
    \int_{\O_F^\times}\psi(ut)\mathrm du = \begin{cases}
        1&\text{if $v(t)>0$},\\
        -\frac1{q-1}&\text{if $v(t)=0$},\\
        0&\text{if $v(t)<0$}.
    \end{cases}
\end{align*}
In our case we let $t=\varpi_F^{-m}\tr(\gamma)$. We then obtain\begin{align*}
    O_\gamma(\one_HT_a) = \vol(I)\begin{cases}
        1&\text{if $nv(\tr\gamma)>\nu(\gamma)+a - n$},\\
        -\frac1{q-1}&\text{if $nv(\tr\gamma)=\nu(\gamma)+a - n$},\\
        0&\text{if $nv(\tr\gamma)<\nu(\gamma)+a - n$}.
    \end{cases}
\end{align*}
Part (d) follows from this and $\vol(I) = \frac{(q-1)^n}{\prod_{j=1}^n(q^j-1)}$. This finishes the proof of \cref{theorem:local_testfunction} in the case when $(a,n)=1$. 

For the proof of \cref{theorem:local_testfunction_count} in the case $(a,n)=1$, for any subset $T\subset\{1,\dots,n\}$ let $U_T$ be the inverse image in $J$ under $J\to J/J^+\cong k_F^n$ of the subspace spanned by the coordinate axes indexed by $T$. Then define $\Psi^0_a$ by \begin{align*}
    \Psi^0_a = \frac{1}{d_\ell}\sum_{T\subset \{1,\dots,n\}} (-1)^{\abs T}\frac{1}{\vol(U_T)}\one_{U_T}.
\end{align*}
Let $\tau$ be an irreducible admissible representation of $\wtilde I/Z$, and assume that $\Psi^0_a$ acts nontrivially on $\tau$. Note that $\Psi^0_a$ is $J^+$-biinvariant, hence $\tau(\Psi^0_a)\ne0$ implies that $\tau$ is trivial on $J^+$. Let $v$ be a non-zero vector in the space of $\tau$ on which $J/J^+$ acts through a character $\chi$. Then we compute \begin{align*}
    \tau(\Psi^0_a)v &= \frac{1}{d_\ell}\sum_{T\subset \{1,\dots,n\}} (-1)^{\abs T}\frac{1}{\vol U_T}\int_{U_T}\chi(g)\mathrm dg\cdot v\\
    &=\frac{1}{d_\ell}\sum_{T\subset \{1,\dots,n\}} (-1)^{\abs T}\one_{\text{$\chi\rvert_{U_T}$ is trivial}}\cdot v\\
    &=\begin{cases}
        \frac{1}{d_\ell}v&\text{$\chi$ is cuspidal},\\
        0&\text{otherwise.}
    \end{cases}
\end{align*}
It then follows from the same argument as in the proof of \cref{lemma:psi_trace} that $\tau(\Psi_a^0)$ is non-zero if and only if $\tau$ is very cuspidal of type $\ell$. Moreover, for irreducible unitary admissible representations $\pi$ of $\overline G$, we obtain $\tr\pi(\Psi_a^0)=0$ unless $\pi$ is supercuspidal of conductor exponent $a(\pi)=a$, in which case $\tr\pi(\Psi_a^0)=1$. Part (b) also follows from the same argument as before. For part (c) we note that $\vol(U_T) = \vol(J^+)[U_T:J^+] = \vol(J^+)q^{\abs T}$. Therefore, by the binomial theorem\begin{align*}
    \Psi_a^0(1) = \frac{1}{d_\ell\vol J^+}\sum_{k=0}^n(-1)^k\binom nkq^{-k} = \frac{(1-q^{-1})^n}{d_\ell\vol J^+}.
\end{align*}
To compute $\vol(J^+)$, note first that $[\GL_n(\O_F):I_1] = \frac{\#\GL_n(k_F)}{q^{n(n-1)/2}} = \prod_{j=1}^n(q^j-1)$ and $[I_j:I_{j+1}] = q^n$ for $j\geq1$. To compute the volume of the image $J^+$ of $I_\ell$ in $\PGL_n(F)$, note that $\O_F^\times\cap I_\ell = 1 + \varpi^{\lceil \ell/n\rceil}\O_F$. Putting this together gives \begin{align*}
    \vol(J^+)^{-1} = \frac{[\GL_n(\O_F):I_\ell]}{[\O_F^\times : \O_F^\times\cap I_\ell]} =\frac{q^{n(\ell-1)}\prod_{j=1}^n(q^j-1)}{(q-1)q^{\lceil \ell/n\rceil-1}}.
\end{align*}
Part (c) then follows.

For part (d) it suffices to bound the sum of the $\abs {c_i}$:\begin{align*}
    \frac{1}{d_\ell\Psi_a^0(1)}\sum_{T\subset \{1,\dots,n\}} \frac{1}{\vol U_T} = \frac{1}{(1-q^{-1})^n}\sum_{k=0}^n\binom nk q^{-k} = \left(\frac{1+q^{-1}}{1-q^{-1}}\right)^n\leq 3^n.
\end{align*}

\subsubsection{Proofs in the case $n\mid a$}
Now assume $n\mid a$ and put $t = a/n\geq2$. The rest of the proof is similar. We just need to change the subgroups $\wtilde I, I_\ell$. To that end introduce the analogous notions from \cite{CarSRGL} in this case: For $j\geq2$, there is an isomorphism $K_{j-1}/K_j\cong M_n(k_F)$ given by $1+\varpi^{j-1}X\mapsto X\bmod \varpi$. Every character $\chi$ of $M_n(k_F)$ is of the form $X\mapsto \psi(\tr(BX))$ for some $B\in M_n(k_F)$. We say that $\chi$ is \textit{cuspidal} if $B$ has irreducible characteristic polynomial (over $k_F$). An irreducible representation $\tau$ of $ZK$ is then \textit{very cuspidal} of type $t$ if it is trivial on $K_t$ and every character $\chi$ occurring in $\tau\rvert_{K_{t-1}}$ is cuspidal. Let $H  = \overline K$ be the image of $K$ in $\overline G$. The analogue of \cref{theorem:supercuspidal_construction} is:\begin{theorem}\label{theorem:supercuspidal_construction2}
    If $a = nt$, then every supercuspidal representation of $\overline G$ with conductor exponent $a$ is of the form $\cInd_H^{\overline G}\tau$ for a unique very cuspidal representation $\tau$ of $ZK$, trivial on $Z$, of type $t$. Conversely, any such induced representation is supercuspidal of conductor exponent $a$.

    Moreover, for any very cuspidal representation $\tau$ of $ZK$ of type $t$, \begin{align*}
        \dim\tau = d_t := q^{n(n-1)(t-1)/2}\prod_{i=1}^{n-1}(q^i-1).
    \end{align*}
\end{theorem}
\begin{proof}
    For the first part see \cite[Theorems 4.2, 8.1 (i)]{CarSRGL}. Note that Carayol talks about twist minimal supercuspidals, but in our case it follows from \cite[Propositions 2.2, 2.4]{CorCF} that any supercuspidal with trivial central character and conductor $nt>n$ is automatically twist minimal. The dimension formula is in \cite[\parS 5.8]{CarSRGL}. 
\end{proof}

Let $K^{\mathrm {irr}}$ be the set of $k\in K$ such that the characteristic polynomial of $k$ modulo $\varpi$ is irreducible and let $H^{\mathrm {irr}}$ be the image in $\overline G$. Then let \begin{align*}
    \Psi_a = \frac{1}{d_t}\one_{H^{\mathrm {irr}}}\Phi_a.
\end{align*}
Then part (c) of \cref{theorem:local_testfunction} is immediate from the definition. Again, $\Psi_a$ is bi-$K_t$-invariant. If $\tau$ is an irreducible representation of $H$ which is trivial on $K_t$, let $v$ be a non-zero vector in its space on which $K_{t-1}$ acts through a character $\chi$ that is trivial on $K_t$. Then by a similar computation as in \cref{lemma:psi_trace}, if we write $x\in K_{t-1}$ as $x = 1 + \varpi^{t-1}y_x$, up to some scalar constant we have\begin{align*}
    \tau(\Psi_a)v &= C\int_{K^{\mathrm {irr}}}T_a(g)\tau(g)v\mathrm dg = C'\int_{K^{\mathrm {irr}}}\int_{K_{t-1}}T_a(gx)\tau(gx)v\mathrm dx\mathrm dg\\
    &=C'\int_{K^{\mathrm {irr}}}\int_{\O_F^\times}\psi(u\varpi^{1-t}\tr g)\int_{K_{t-1}}\psi(u\tr (gy_x))\chi(x)\mathrm dx\mathrm du(\tau(g)v)\mathrm dg.
\end{align*}
The innermost integral is (up to a scalar) \begin{align*}
    q^{-n^2}\sum_{y\in M_n(k_F)}\psi(u\tr(gy))\chi(y).
\end{align*}
If we write $\chi(y) = \psi(\tr (By))$, then we see that the sum is equal to $1$ if $B = -ug\bmod\varpi$ and $0$ otherwise. In particular, since $ug\in K^{\mathrm {irr}}$, we conclude that if $\tau(\Psi_a)v\ne0$, then $\chi$ is cuspidal. Moreover, we see that if $\chi$ is cuspidal, then the integral is $0$ if $g\in K - K^{\mathrm{irr}}$, so that for supercuspidal representations of conductor $a$ we may replace $H^{\mathrm{irr}}$ by $H$. The same reasoning and computations as in the case $(a,n)=1$ then show parts (a) and (b).

For the computation of the orbital integral (d), we claim that if $\gamma$ is a regular elliptic element whose characteristic polynomial has integral coefficients and is irreducible modulo $\varpi$, then $O_\gamma(\one_{H^{\mathrm {irr}}}) = 1$. To show this, let $L = F(\gamma)$. We may assume after conjugation that $\gamma\in K$. The assumptions imply that $L/F$ is unramified and $\O_L = \O_F[\gamma]$. Identify $L$ with $F^n$ via the power basis given by $\gamma$. Then $g\in \GL_n(F)$ satisfies $g^{-1}\gamma g\in H^{\mathrm {irr}}$ if and only if $g^{-1}\gamma g\in K$ if and only if the lattice $g\O_L$ is stable under $\gamma$. This is the case if and only if $g\O_L$ is a fractional $\O_L$-ideal. These form a single $L^\times$-orbit and the stabilizer of $\O_L$ is $\O_L^\times$, hence \begin{align*}
    O_\gamma(\one_{H^{\mathrm {irr}}}) = \vol(G_\gamma\lquot G_\gamma K) = \vol(\O_L^\times\lquot K) = 1.
\end{align*}
For general regular elliptic $\gamma$ with $n\mid \nu(\gamma)$ apply this computation to $\gamma_0 = \varpi^{-\nu(\gamma)/n}\gamma$. Part (d) of \cref{theorem:local_testfunction} follows from this and the previous computation of $T_a(\gamma)$.

Finally, we need to show \cref{theorem:local_testfunction_count} in the case $n\mid a$. Let $J = \overline{K_{t-1}}, J^+=\overline{K_t}$. Then $J/J^+\cong M_n(k_F)/(k_F\cdot \id)$. Let $\CC_a$ be the set of cuspidal characters on $J/J^+$. For $g\in J$ we let \begin{align*}
    \Psi^0_a(g) = \frac{1}{d_t\vol(J)}\sum_{\chi\in \CC_a}\chi(g),
\end{align*}
and extend $\Psi^0_a$ by zero to $\overline G$. It follows from \cref{theorem:supercuspidal_construction2} that this satisfies parts (a) and (b) in \cref{theorem:local_testfunction_count}.

For part (c), we need to evaluate $\#{\CC_a}$. We need to count trace $0$ matrices in $M_n(k_F)$ with irreducible characteristic polynomial. It is easily seen (e.g.\ by looking at the extension $\F_{q^n}/\F_q$) that there are $\frac{q^{n-1}-1}{n}$ monic irreducible polynomials of degree $n$ and trace coefficient $0$ over $k_F$. Any matrix in $M_n(k_F)$ with irreducible characteristic polynomial has centralizer in $\GL_n(k_F)$ isomorphic to $\F_{q^n}^\times$, hence if we let $\kappa = \#\GL_n(k_F)$, we get \begin{align*}
    \#\CC_a = \frac{\kappa(q^{n-1}-1)}{n(q^n-1)}.
\end{align*}
Moreover, by considering the filtration $K_j$ it is not difficult to see that \begin{align*}
    \vol(J)^{-1} = [H : J] = \frac{\kappa q^{(n^2-1)(t-2)}}{q-1}.
\end{align*}
Substituting all these into $\Psi^0_a(1) = \frac{\#\CC_a}{d_t\vol(J)}$ gives part (c).

For part (d), let $k_F^\times$ act on $\CC_a$ by $(r\cdot \chi)(y) = \chi(ry)$ for $y\in M_n(k_F)$ and $r\in k_F^\times$. For $[\chi]\in \CC_a/k_F^\times$ let $U_{[\chi]}$ be the intersection of the kernels of the characters in $[\chi]$. For $g\in J$ let $y_g$ denote its image in $M_n(k_F)/(k_F\cdot\id)$. Then \begin{align*}
    \Psi^0_a(g) = \frac{1}{d_t\vol(J)}\sum_{[\chi]\in \CC_a/k_F^\times}\sum_{r\in k_F^\times}\chi(ry_g) = \frac{1}{d_t\vol(J)}\sum_{[\chi]\in \CC_a/k_F^\times}(q\one_{U_{[\chi]}}(g)-1).
\end{align*}
Hence, \begin{align*}
    \frac{\Psi^0_a}{\Psi^0_a(1)} = \frac{1}{\#\CC_a}\sum_{[\chi]\in \CC_a/k_F^\times}(q\one_{U_{[\chi]}}-\one_{J}) = \Big(\frac{q}{\#\CC_a}\sum_{[\chi]\in \CC_a/k_F^\times}\one_{U_{[\chi]}}\Big)-\frac{1}{q-1}\one_{J}.
\end{align*}
Part (d) follows (in fact with the better bound of $\frac{q+1}{q-1}\leq 3$ for $\sum\abs{c_i}$).

\subsection{Proof of \cref{theorem:numerator_trace}}
Let $G = \GL_n, \overline G =\PGL_n, Z = Z(G)$ as algebraic groups over $\Q$. We define a test function $\varphi\in C_c^\infty(\overline G(\A_\Q))$ by $\varphi = \bigotimes_{v}\varphi_v$ with $\varphi_v\in C_c^\infty(\overline G(\Q_v))$ as follows.
\begin{itemize}
    \item For $v=p\in S$ we let $\varphi_p$ be the function $\Psi_{a_p}$ from \cref{theorem:local_testfunction} constructed in the previous subsection.
    \item For $v = P$ let $\varphi_v = \one_{Z(\Q_P)\backslash \GL_n(\Z_P)\diag(P, 1,\dots, 1)\GL_n(\Z_P)Z(\Q_P)}$. This acts as the Hecke operator on the $P$-adic representations and satisfies $\tr\pi_P(\varphi_v)=P^{(n-1)/2}\lambda_{P}(\pi_P)$ for an unramified representation $\pi_P$ of $\PGL_n(\Q_P)$.
    \item For $v=q\nmid NP$ let $\varphi_v = \one_{Z(\Q_q)\backslash \GL_n(\Z_q)Z(\Q_q)}$.
    \item For $v = \infty$ let $\varphi_\infty = f$.
\end{itemize}

Parts (b) and (c) of \cref{theorem:local_testfunction} imply that the simple trace formula of Deligne--Kazhdan \cite[Corollary 18.4.1]{GetHahAR} is applicable and we obtain using the multiplicity-one theorem \cite[Theorem 11.4.3]{GetHahAR}:
\begin{align*}
    \sum_{\pi}\tr\pi(\varphi) = J_{\cusp}(\varphi) = J_{\mathrm{ell}}(\varphi) = \sum_{[\gamma]}\int_{\overline G_\gamma(\Q)\backslash\overline G(\A_\Q)}\varphi(g^{-1}\gamma g)\mathrm dg.
\end{align*}
Here the sum on the left hand side runs over cuspidal automorphic representations of $\PGL_n(\A_\Q)$, while the sum on the right runs through elliptic conjugacy classes in $\PGL_n(\Q)$. The elliptic classes are those whose lifts to $\GL_n$ have irreducible minimal polynomial. Since $n$ is prime these are either the identity class or those whose lifts have irreducible characteristic polynomial. The identity does not contribute since $\varphi(1)=0$. It follows from Part (a) of \cref{theorem:local_testfunction} and the choice of the test functions away from $S$ that the spectral side is \begin{align*}
    \sum_{\pi}\tr\pi(\varphi) =\sum_{\pi\in\FF_{a, S}}h_f(\pi_\infty)\overline{\epsi(\pi)}P^{(n-1)/2}\lambda_P(\pi).
\end{align*}
Here we used that for an $\gO(n)$-spherical representation of $\GL_n(\R)$ with trivial central character, the root number is $1$. The rest of the section is devoted to computing the geometric side. It will be more convenient to work with orbital integrals on $\GL_n$. For that note that since $n$ is odd, we have $\overline G(\Q)_\gamma = \overline{G(\Q)_\gamma}$ for any $\gamma\in G(\Q)$. Next note that if $\wtilde\gamma\in \overline G(\Q)$ is such that $g\mapsto \varphi(g^{-1}\wtilde\gamma g)$ is not identically $0$, then $\wtilde\gamma$ has exactly one lift to $\gamma\in G(\Q)$ with $\det\gamma=N^eP$ since $a_p\equiv-e_p\bmod n$ for $p\in S$. Furthermore, $\gamma$ is integral over $\Z$. We may then write \begin{align*}
    J_{\mathrm{ell}}(\varphi)&=\sum_{\substack{\text{elliptic $[\gamma]\subset G(\Q)$}\\\det\gamma=N^eP}}\int_{{G_\gamma(\Q)}Z(\A_\Q)\backslash G(\A_\Q)}\varphi(g^{-1}\gamma g)\mathrm dg.
\end{align*}
The sum runs over non-central elliptic conjugacy classes in $G(\Q)$ of determinant $N^eP$. For such a non-central elliptic $\gamma$, $L = L_\gamma:=\Q[\gamma]\subset M_n(\Q)$ is a degree $n$ extension of $\Q$ and $G_\gamma(\Q) = L^\times, G_\gamma(\A_\Q)=\A_L^\times$. We then further write as in \cite[p.\ 215]{GJFGL2APV},\begin{align*}
     J_{\mathrm{ell}}(\varphi)&=\sum_{\substack{\text{elliptic $[\gamma]\subset G(\Q)$}\\\det\gamma=N^e P}}\int_{{L_\gamma}^\times Z(\A_\Q)\backslash G(\A_\Q)}\varphi(g^{-1}\gamma g)\mathrm dg\\
     &=\sum_{\substack{\text{elliptic $[\gamma]\subset G(\Q)$}\\\det\gamma=N^e P}}\vol({L_\gamma}^\times\A_\Q^\times\lquot \A_{L_\gamma}^\times)O_\gamma(f)\prod_{v<\infty} O_\gamma(\varphi_v).
\end{align*}
Fix $\gamma\in G(\Q)$ elliptic with $\det \gamma = N^eP$ for which the product of the finite orbital integrals is nonzero. We already noted that its characteristic polynomial has integral coefficients, which we will now examine further. First consider $p\in S$. Then $v_p(\det \gamma) = e_p$, so by parts (c) and (d) of \cref{theorem:local_testfunction}, the local orbital integral $O_\gamma(\varphi_p)$ is $0$, unless $p^{m_p}\mid \tr\gamma$ and either $e_p\ne0$ or the characteristic polynomial of $\gamma$ is irreducible modulo $p$. In particular, the contribution of the conjugacy class of $\gamma$ vanishes if $N^m\nmid \tr(\gamma)$. Recall that we abbreviate $N^m = \prod_{p\in S} p^{m_p}$. We will therefore write $\tr(\gamma)=N^m r$ with $r\in\Z$.
Let $F = F_{N^mr, b, N^eP} = t^n - N^m rt^{n-1} -\sum_{i=2}^{n-1}b_it^{n-i}-N^eP$ be the characteristic polynomial of $\gamma$. From (c) of \cref{theorem:local_testfunction}, if $O_\gamma(\varphi_p)\ne0$, then $L_p:= L\otimes\Q_p$ is a field, so there is exactly one prime $\fP$ lying above $p$. Write $B = (B_i)_{2\leq i<n}$ with $B_i = N^{\lceil ie/n\rceil}$ and set $Bs = (B_is_i)_{2\leq i<n}$ for $s\in\Z^{n-2}$. Then nonvanishing of the orbital integral and $\det\gamma = N^eP$ imply that $p^{\lceil ie_p/n\rceil}\mid b_i$ for $i=2,\dots,n-1$. 

Conversely, it is not difficult to see (e.g.\ using the Newton polygon) that if $b\in\Z^{n-2}$ is such that $N^{\lceil ie/n\rceil}\mid b_i$ for all $i=2,\dots,n-1$, then $F=t^n - N^m rt^{n-1} -\sum_{i=2}^{n-1}b_it^{n-i}-N^eP$ is irreducible over $\Q_p$ for $p\in S_+$. We then get from \cref{theorem:local_testfunction}, part (d), \begin{align*}
    &\prod_{p\in S}O_\gamma(\varphi_p) \\
    &= \one_{\text{$B_i\mid b_i$ for $2\leq i<n$}}\prod_{p\in S_0}\Big(\one_{\text{$F\bmod p$ is irreducible}}\frac{p^{a_p/2}(1-p^{-n})}{p-1}\Big)\prod_{p\in S_+}p^{(nm_p-e_p-1)/2}c_N(r).
\end{align*} 
Therefore, we may replace the sum over $[\gamma]$ in the support of the nonarchimedean orbital integral by a sum over $r\in\Z, s\in \Z^{n-2}$ such that the resulting polynomial is irreducible modulo every $p\in S_0$.

Let $R = \Z[\gamma]\cong R_{N^mr, Bs, N^eP}$. It is a (possibly non-maximal) order in $R\otimes\Q=L$. Let $q$ be any rational prime. Then by Yun \cite[p. 403]{YunOIDZF} we have \begin{align*}
    \wtilde J_{R_q}(1) = O_\gamma(\one_{M_n(\Z_q)})=\int_{G_\gamma(\Q_q)\backslash G(\Q_q)}\one_{M_n(\Z_q)}(g^{-1}\gamma g)\mathrm dg.
\end{align*}
In our case, if $q\nmid NP$, then $\det(g^{-1}\gamma g)\in\Z_q^\times$, so \begin{align*}
    \wtilde J_{R_q}(1) = O_\gamma(\varphi_q).
\end{align*}
For $q=P$ we also obtain (by elementary divisors) $\wtilde J_{R_P}(1) = O_\gamma(\varphi_P)$. Hence, \begin{align*}
    \prod_{v<\infty} O_\gamma(\varphi_v) &=\prod_{q\notin S}\wtilde J_{R_q}(1) \prod_{p\in S}O_\gamma(\varphi_p)\\
    &=\prod_{q}\wtilde J_{R_q}(1)\prod_{p\in S}\frac{O_\gamma(\varphi_p)}{\wtilde J_{R_p}(1)}\\
    &=[\O_L:R]\frac{J_R(s)}{\zeta_L(s)}\Big\vert_{s=1}\prod_{p\in S}\frac{O_\gamma(\varphi_p)}{\wtilde J_{R_p}(1)}.
\end{align*}
We also have by \cite[Theorem 4.4.1]{TatT} (taking into account our measure normalization), \begin{align*}
    \vol({L_\gamma}^\times\A_\Q^\times\lquot \A_{L_\gamma}^\times) = n\abs{\disc L}^{1/2}\Res_{s=1}\zeta_L(s).
\end{align*}
Therefore, \begin{align*}
     J_{\mathrm{ell}}(\varphi)&=\sum_{\substack{\text{elliptic $[\gamma]\subset G(\Q)$}\\\det\gamma=N^e P,\\ \prod_{p}O_\gamma(\varphi_p)\ne0}}O_\gamma(f)n\abs{\disc L}^{1/2}[\O_L:R]\Res_{s=1}\zeta_L(s)\frac{J_R(s)}{\zeta_L(s)}\Big\vert_{s=1}\prod_{p\in S}\frac{O_\gamma(\varphi_p)}{\wtilde J_{R_p}(1)}\\
     &=n\sum_{\substack{\text{elliptic $[\gamma]\subset G(\Q)$}\\\det\gamma=N^e P,\\\prod_{p}O_\gamma(\varphi_p)\ne0}}O_\gamma(f)\abs{\disc R}^{1/2}L_R(1)\prod_{p\in S}\frac{O_\gamma(\varphi_p)}{\wtilde J_{R_p}(1)}.
\end{align*}

\begin{lemma}
    Suppose $\gamma$ is such that $\det \gamma = N^eP$ and $\prod_{p}O_\gamma(\varphi_p)\ne0$. For $p\in S$, we have \begin{align*}
        \wtilde J_{R_p}(1) = \begin{cases}
            1&\text{if $p\in S_0$},\\
            p^{(n-1)(e_p-1)/2}L_{R,p}(1)&\text{if $p\in S_+$}.
        \end{cases}
    \end{align*}
\end{lemma}
\begin{proof}
    If $p\in S_0$, then $L_p/\Q_p$ is unramified of degree $n$ and $R_p = \O_{L_p}$. Then $J_{R_p} = \zeta_{L_p}$ and the first case follows. If $p\in S_+$, then $L_p/\Q_p$ is totally ramified and then by basic algebraic number theory (see e.g.\ the proof of \cite[Proposition I 23]{LanANT}), the elements $p^{-\lfloor ie_p/n\rfloor}\gamma^i$ for $0\leq i<n$ form a basis of $\O_{L_p}$. Hence, $[\O_{L_p} : R_p] = p^{\sum_{i=0}^{n-1}\lfloor ie_p/n\rfloor} = p^{(n-1)(e_p-1)/2}$ and the claim follows since $\zeta_p = \zeta_{L_p}$ in the totally ramified case.
\end{proof}
Hence, we may write:\begin{align*}
    J_{\mathrm{ell}}(\varphi) &=n\prod_{p\in S_0}\frac{p^{a_p/2}(1-p^{-n})}{p-1}\prod_{p\in S_+}p^{(nm_p + n-ne_p-2)/2}\\
    &\hspace{1em}\cdot\sideset{}{^{*}}\sum_{r\in \Z, s\in\Z^{n-2}}O_{\gamma_{N^mr, Bs, N^eP}}(f)\abs{\disc R_{N^mr, Bs, N^eP}}^{1/2}L^{S_+}_{R_{N^mr, Bs, N^eP}}(1)c_N(r).
\end{align*}
Here $\sum^*$ means to only sum over those $r,s$ for which $F = t^n - N^m rt^{n-1} -\sum_{i=2}^{n-1}B_is_it^{n-i}-N^eP$ is irreducible modulo every $p\in S_0$. We also note from the proof that if $p\in S_0$, then $L_{R,p}(1)=\zeta_{L_p}(1)\zeta_p^{-1}(1) = \frac{1-p^{-1}}{1-p^{-n}}$. Therefore, \begin{align*}
    L^{S_+}_{R_{N^mr, Bs, N^eP}}(1) = L^{S}_{R_{N^mr, Bs, N^eP}}(1)\prod_{p\in S_0}\frac{1-p^{-1}}{1-p^{-n}}.
\end{align*}

Let $\gamma\in \GL_n(\R)$ be regular semisimple with characteristic polynomial $F_w$ where $w = (A,b,C)$ and $C = \det\gamma>0$. Put $x = (w_iC^{-i/n})_{1\leq i<n}$. Since $F_{(x,1)}(t) = C^{-1}F_w(C^{1/n}t)$, the matrix $C^{-1/n}\gamma$ is conjugate to $\gamma_{(x,1)}$ and $\Delta(x) = C^{-(n-1)}\disc F_w$. Scalar multiplication leaves the orbital integral of $f$ unchanged, hence \begin{align}\label{theta_f_scaling}
    \theta_f(x) = C^{-(n-1)/2}\abs{\disc F_w}^{1/2} O_\gamma(f).\tag{$*$}
\end{align}
For $w = (N^mr,Bs,N^eP)$ we have $x = x^P_{r,s} = \left(\frac{N^mr}{(N^eP)^{1/n}}, \left(\frac{B_is_i}{(N^eP)^{i/n}}\right)_{2\leq i<n}\right)$ and $\disc F_w = \disc R_w$. Then:
\begin{align*}
    O_{\gamma_{N^mr, Bs, N^eP}}(f)\abs{\disc R_{N^mr, Bs, N^eP}}^{1/2} = (N^eP)^{(n-1)/2}\theta_f(x_{r,s}^P),
\end{align*}
and \cref{theorem:numerator_trace} follows upon putting this and the previously obtained formula for $J_{\mathrm{ell}}$ together and dividing both sides by $P^{(n-1)/2}$.

\subsection{Proof of \cref{theorem:denominator_trace}}
Consider the test function $\varphi^0 = \bigotimes_v\varphi_v^0\in C_c^\infty(\overline G(\A_\Q))$, where the local factors are defined as follows. \begin{itemize}
    \item For $v = p\in S$ we let $\varphi_p^0$ be the function $\Psi_{a_p}^0$ from \cref{theorem:local_testfunction_count}.
    \item For $v = q\notin S$ finite, let $\varphi_v^0 = \one_{Z(\Q_q)\backslash \GL_n(\Z_q)Z(\Q_q)}$.
    \item For $v = \infty$ let $\varphi_\infty^0 = f$.
\end{itemize}

By part (b) of \cref{theorem:local_testfunction_count}, the spectral side of the trace formula applied to $\varphi^0$ consists of only the cuspidal spectrum, so \begin{align*}
    \sum_\pi \tr\pi(\varphi^0) = J_{\mathrm{geom}}(\varphi^0),
\end{align*}
where the left side runs over cuspidal automorphic representations $\pi$ of $\PGL_n(\A_\Q)$. Moreover, by part (a) of \cref{theorem:local_testfunction_count}, the spectral side simplifies to
\begin{align*}
    \sum_\pi \tr\pi(\varphi^0) = \sum_{\pi\in \FF_{a, S}}h_f(\pi_\infty).
\end{align*}
We may write the geometric side as \begin{align*}
    J_{\mathrm{geom}}(\varphi^0) = J_{\mathrm{c}}(\varphi^0) + J_{\mathrm{nc}}(\varphi^0).
\end{align*}
Here $J_{\mathrm{c}}(\varphi^0)$ is the central contribution and is given by \begin{align*}
    J_{\mathrm{c}}(\varphi^0) = \vol(\overline G(\Q)\lquot \overline G(\A_\Q))\varphi^0(1).
\end{align*}
First consider the case where $S$ contains at least two primes. In this case the simple trace formula \cite[Corollaries 7.3, 7.4]{ArtITFII} is applicable and the non-central contribution $J_{\mathrm{nc}}(\varphi^0)$ is the contribution of the regular elliptic conjugacy classes (since $n$ is prime). Let $\overline\gamma$ be a regular elliptic element in $\overline G(\Q)$ for which the function $g\mapsto \varphi^0(g^{-1}\overline\gamma g)$ on $\overline G(\A_\Q)$ is not identically $0$. Then there is a unique lift $\gamma$ of $\overline \gamma$ to $G(\Q)$ with $\det\gamma =1$, and $\gamma$ is integral over $\Z$. Let $\disc \gamma$ denote the discriminant of the characteristic polynomial of $\gamma$. Since $\varphi^0_\infty=f$ has compact support, $\abs{\disc \gamma}\leq C_f$ for some constant $C_f$ depending only on $f$. For $p\in S$, we have $g_p^{-1}\gamma g_p\in \Z_p^\times(1 + p^{m_p-1}M_n(\Z_p))$ for some $g_p\in \GL_n(\Q_p)$ by part (d) of \cref{theorem:local_testfunction_count}. If we write $g_p^{-1}\gamma g_p = u_p\id + p^{m_p-1}X_p$ with $u_p\in \Z_p^\times, X_p\in M_n(\Z_p)$, then $\disc\gamma = \disc(g_p^{-1}\gamma g_p) = p^{(m_p-1)n(n-1)}\disc X_p$ and $\disc X_p\in \Z_p$. Hence, if $\max_{p\in S}m_p$ is large enough, we conclude $\disc\gamma=0$, which is impossible.

Next consider the case $S = \{p\}$. The previous argument still applies to the elliptic contribution. However, in this case it is possible that more terms contribute to $J_{\mathrm{nc}}(\varphi^0)$. It should be possible to bound this directly using Arthur's expansion of the geometric side, but we will content ourselves by applying a result from \cite{FinLapLMP}. More precisely, we apply \cite[Theorem 3.2]{FinLapLMP} to the compact subgroups $U_j\times\prod_{q\ne p}\overline{\GL_n(\Z_q)}$ where the $U_j$ are from part (d) of \cref{theorem:local_testfunction_count}. In the notation of that theorem, we take $S = \{\infty\}$, $\mathbf{K}_0^S = \overline{\GL_n(\what \Z)}$, and $h_S = f$. Then their theorem gives \begin{align*}
    \abs{J_{\mathrm{nc}}(\varphi^0)}\ll_{n, f}\Psi^0_{a_p}(1)p^{-\delta(m_p-1)}.
\end{align*}

\section{Local Density and Order $L$-values}\label{section:local_density}
We begin with a few lemmas in order to prove our main theorem. For an order $R$ (which here need not be an integral domain), write the Dirichlet series of $L_R(s)$ as $\sum_{d=1}^\infty\frac{\lambda_R(d)}{d^s}$. For $A,C\in\Z,b\in\Z^{n-2}$ let $\lambda_{A,b,C}(d):=\lambda_{R_{A,b,C}}(d)$ and similarly $j_{A,b,C}(d) = j_{R_{A,b,C}}(d)$.

\begin{lemma}\label{lemma:jR_bound}
    Let $F\in \Z_p[t]$ be monic of degree $n$ and $R = \Z_p[t]/(F)$. Then for $e\geq1$, we have \begin{align*}
        j_R(p^e)\ll_n (e+1)^n p^{e -\lceil e/n^2\rceil}.
    \end{align*}
\end{lemma}
We remark that this bound is certainly not optimal, but it suffices for our applications.
\begin{proof}
    Fix an abelian group $A$ of order $p^e$. Let $X = X_A $ be the set of ideals $I$ of $R$ with $(R/I, +)\cong A$. Such ideals are determined by pairs $(\Phi, v)$ where $\Phi\in \End_\Z(A)$ with $F(\Phi)=0$ and $v$ is a cyclic vector for $\Phi$, i.e.\ $\Z[\Phi]v = A$. Indeed, $\Phi$ gives rise to an $R$-module structure on $A$, and the map $g\mapsto g(\Phi)v$ is a surjective $R$-module map $R\to A$, so its kernel is an element of $X$. Two such pairs $(\Phi, v), (\Phi', v')$ give rise to the same ideal in $X$ if and only if there is an automorphism $K\in\Aut_\Z(A)$ with $K\circ\Phi = \Phi'K, Kv = v'$. Since this action of $\Aut_\Z(A)$ on the set of pairs $(\Phi, v)$ is free, we obtain \begin{align*}
        \abs X = \frac{1}{\abs{\Aut_\Z(A)}}\sum_{(\Phi, v)}1\leq p^e\frac{\abs{\{\Phi\in \End_\Z(A)\mid F(\Phi)=0\}}}{\abs{\Aut_\Z(A)}}.
    \end{align*}
    Let $p^a$ denote the exponent of $A$. Then we note that \begin{align*}
        \abs{\{\Phi\in \End_\Z(A)\mid F(\Phi)=0\}} &= p^{-a}\sum_{u\bmod p^a}\abs{\{\Phi\in \End_\Z(A)\mid F(\Phi+u\id_A)=0\}}\\
        &=p^{-a}\sum_{\Phi\in\End_\Z(A)}\abs{\{u\bmod p^a\mid F(\Phi+u\id_A)=0\}}.
    \end{align*}
    Fix a cyclic summand of order $p^a$ of $A$ as well as a complement, and consider the diagonal component of $F(\Phi + u\id_A)$ on this summand. This component is a monic polynomial of degree $n$ in $u$. By \cite[(44)]{StePC}, such a polynomial has at most $np^{\lfloor((n-1)/n)a\rfloor} = np^{a - \lceil a/n\rceil}$ roots modulo $p^a$. Hence, \begin{align*}
        \abs X\leq np^{e- \lceil a/n\rceil}\frac{\abs{\End_\Z(A)}}{\abs{\Aut_\Z(A)}}.
    \end{align*}
    We may assume that $X\ne\emptyset$. Then $A$ is a quotient of $R \cong\Z_p^n$, so it has at most $n$ cyclic summands and so $a\geq e/n$. It follows from \cite[II (1.6)]{MacSF} that \begin{align*}
        \frac{\abs{\End_\Z(A)}}{\abs{\Aut_\Z(A)}} \ll_n 1.
    \end{align*}
    Finally, note that there are at most $(e+1)^n$ nonisomorphic abelian groups of order $p^e$ with at most $n$ cyclic summands. The claim follows.
\end{proof}
\begin{corollary}\label{corollary:LR_truncation}
    Let $F\in \Z[t]$ be monic irreducible of degree $n$ and $R = \Z[t]/(F)$. For $T\geq1$, we have\begin{align*}
        L_R^S(1) = \sum_{\substack{d\leq T\\(d,N)=1}}\frac{\lambda_R(d)}{d} + O_{n,S,\epsi}\left(\abs{\disc R}^\epsi T^{-1/(2n^2)+\epsi}\right).
    \end{align*}
\end{corollary}
\begin{proof}
    We have $L_R(s) = \frac{J_R(s)}{\zeta(s)}$. Note that for any prime $p$ where $R$ is maximal, the local Euler factor of $J_R(s)$ is equal to the local Euler factor of $\zeta_L(s)$, where $L = R\otimes\Q$. Hence, \begin{align*}
        L_R^S(s) = \frac{\zeta_L(s)}{\zeta(s)}\prod_{p\in S}\frac{\zeta_p(s)}{\zeta_{L_p}(s)}\prod_{\substack{q\mid \disc R\\q\notin S}}J_{R_q}(s)\zeta_{L_q}(s)^{-1}.
    \end{align*}
    Let $\eta = \frac{1}{2n^2}$ and $\Re s>1-\eta$. It is easy to see that $\abs{\zeta_{L_p}(s)^{-1}}\ll_n1$ for any $p$. It follows from \cref{lemma:jR_bound} that \begin{align*}
        \abs{J_{R_p}(s)} &= \abs{\sum_{e=0}^\infty \frac{j_{R_p}(p^e)}{p^{se}}}\ll_n\sum_{e=0}^\infty (e+1)^n p^{e/(2n^2) - \lceil e/n^2\rceil}\ll_n1.
    \end{align*}
    Thus, \begin{align*}
        \abs{\prod_{\substack{q\mid \disc R\\q\notin S}}J_{R_q}(s)\zeta_{L_q}(s)^{-1}}\ll_{n,\epsi}\abs{\disc R}^\epsi.
    \end{align*}
    Also the product over $p\in S$ clearly is $O_{n,S}(1)$ throughout $\Re s>1-\eta$.
    Let $\wtilde \zeta_L(s) = \frac{s-1}{s+1}\zeta_L(s)$ and $\wtilde \zeta(s)=\frac{s-1}{s+1}\zeta(s)$. Using the Riemann Hypothesis and the Generalized Lindelöf Hypothesis for $\zeta_L$, we have by \cite[Theorem 5.19]{IwaKowAnaNT}\begin{align*}
        \fabs{\wtilde \zeta_L(s)}&\ll_{n,\epsi}\abs{\disc L}^\epsi(\abs s + 3)^\epsi,\\
        \fabs{\wtilde \zeta(s)}&\gg_\epsi(\abs s + 3)^{-\epsi}
    \end{align*} for any $\epsi>0$ and $s$ with $1-\eta<\Re s <2$. It also follows from \cref{lemma:jR_bound} that $\lambda_R(d)\ll_{n,\epsi} d^{1-1/n^2+\epsi}$, so in particular $\sum_{d=1}^\infty \frac{\abs{\lambda_R(d)}}{d^2}\ll_n1$. These bounds together with Perron's formula easily imply the claim.
\end{proof}

\begin{lemma}\label{lemma:lambda_mod_n}
    For $d\geq1$, $\lambda_{A,b,C}(d)$ and $j_{A,b,C}(d)$ depend only on $(A,b,C)$ modulo $d$.
\end{lemma}
\begin{proof}
    Let $R = R_{A,b,C}$. Write $J_R(s) = \sum_{m\geq 1}\frac{j_R(m)}{m^s}$, so that $\lambda_{A,b,C}(d) = \sum_{m\mid d}j_R(m)\mu(d/m)$. Hence, it suffices to show that $j_R(m)$ depends only on $(A,b,C)$ modulo $m$. By definition, $j_R(m)$ is the number of ideals of $R$ of index $m$. All those ideals contain $mR$, so they are precisely the index $m$ ideals in $R/mR = (\Z/m\Z)[t]/(F_{A,b,C}(t))$. It is clear that this ring only depends on $A,b,C$ mod $m$.
\end{proof}

For $A,C\in\Z$ and $d\geq1$ let \begin{align*}
    \wtilde \lambda_{A,C}(d) &= \begin{cases}
        \frac{1}{d^{n-2}}\sum_{b\in(\Z/d\Z)^{n-2}}\lambda_{A, b, C}(d) & \text{if $(d,C)=1$},\\
        0 & \text{if $(d, C)>1$}.
    \end{cases}\\
    \wtilde j_{A,C}(d) &= \begin{cases}
        \frac{1}{d^{n-2}}\sum_{b\in(\Z/d\Z)^{n-2}}j_{A, b, C}(d) & \text{if $(d,C)=1$},\\
        0 & \text{if $(d, C)>1$}.
    \end{cases}
\end{align*}
By \cref{lemma:lambda_mod_n}, this is well-defined. The Chinese Remainder Theorem shows that $\wtilde \lambda_{A,C}(d),\wtilde j_{A,C}(d)$ are multiplicative in $d$.

Again by \cref{lemma:lambda_mod_n}, $\lambda_{A,b, C}(q^e)$ and $j_{A,b,C}(q^e)$ extend to locally constant functions of $(A,b,C)$ on $\Z_q^n$, and similarly $\wtilde\lambda_{A,C}(q^e)$ and $\wtilde j_{A,C}(q^e)$ extend to locally constant functions of $(A,C)$ on $\Z_q^2$. For $d\geq1$ with $(d,N)=1$ and $A, C\in \prod_{q\notin S}\Z_q$, we define \begin{align*}
    \wtilde\lambda_{A,C}(d) = \prod_{q^h\parallel d}{\wtilde\lambda_{A_q,C_q}(q^h)}.
\end{align*}

Let \begin{align*}
    \DD_q(A,C) := \sum_{e=0}^{\infty}\frac{\wtilde \lambda_{A,C}(q^e)}{q^e}.
\end{align*}
It follows easily from \cref{lemma:jR_bound} that this is absolutely and uniformly convergent in $(A,C)\in\Z_q\times\Z_q$. In particular, this defines a continuous function on $\Z_q\times \Z_q$. For $C\in q\Z_q$, we have $\DD_q(A,C)=1$.

For $v = \infty$ and $A\in\R, C\in\R_{>0}$, we will define the archimedean local density by \begin{align*}
    \DD_\infty(A, C) = C^{-1/n}I_f(A/C^{1/n}).
\end{align*}
\begin{lemma}\label{lemma:If_continuous}
    $I_f$ is continuous and compactly supported.
\end{lemma}
\begin{proof}
    We know that $\theta_f$ is bounded and compactly supported, see e.g.\ \cite[Theorem 17.1]{HarHARRG} and also \cite[p.\ 420]{GonKwaMilWonEOI}. For $u\in \R$, the set of $v\in\R^{n-2}$ for which the discriminant of $T^n -uT^{n-1}-\sum_{i=2}^{n-1}v_iT^{n-i}-1$ vanishes is a null set, and $\theta_f$ is a continuous function at all points where this discriminant does not vanish. Then the lemma follows easily from dominated convergence.
\end{proof}
\begin{lemma}
    Let $p$ be a prime and $A\in\Z_p, C\in\Z_p^\times$. We have \begin{align*}
        \wtilde j_{A,C}(1) = 1, \quad \wtilde j_{A,C}(p) = 1-p^{-1},
    \end{align*}
    and for $e\geq2$, \begin{align*}
        \wtilde j_{A,C}(p^e)\ll_n (e+1)^np^{e-1-\lceil e/n^2\rceil}.
    \end{align*}
\end{lemma}
\begin{proof}
    $\wtilde j_{A,C}(1) = 1$ is obvious. For the value at $p$ note that $j_{A,b,C}(p)$ is the number of distinct roots of $F_{A,b,C}$ modulo $p$. Since $p\nmid C$, $0$ is not a root. For any $x\in (\Z/p\Z)^\times$ and $b_2,\dots,b_{n-2}\in\Z/p\Z$ the condition $F_{A,b,C}(x)=0$ determines $b_{n-1}$ uniquely modulo $p$. This gives the value for $\wtilde j_{A,C}(p)$. 
    
    For the bound, suppose first that $b$ is such that $F = F_{A,b,C}$ is separable modulo $p$. There are unramified extensions $L_1, \dots, L_h/\Q_p$ (indexed by the irreducible factors of $F$ over $\Q_p$) such that $R_p = \prod_{i=1}^h\O_{L_i}$. In this case $J_{R_p}(s) = \prod_{i=1}^h(1-p^{-f_is})^{-1}$ where $f_i$ is the (residue) degree of $L_i$ over $\Q_p$, and we obtain that $j_R(p^e)$ is the number of tuples $(a_1,\dots,a_h)\in\Z_{\geq0}^h$ with $\sum_{i=1}^h f_ia_i = e$, which is clearly bounded by $(e+1)^n$. So in this case the bound from \cref{lemma:jR_bound} improves. It remains to estimate the number of $b$ for which $F_{A,b,C}$ is inseparable modulo $p$. Fix $(b_2,\dots,b_{n-2})\in(\Z/p^e\Z)^{n-3}$. For any $b_{n-1}\in \Z/p^e\Z$ write $F = G - b_{n-1}t$. Then any repeated root (in some extension of $\F_p$) of $F$ is a root of $t G' - G$ which is a polynomial of degree $\leq n$ and non-zero modulo $p$ since its constant term is $C\not\equiv0\bmod p$. Hence there are at most $n$ repeated roots and any of them uniquely determines $b_{n-1}$ modulo $p$, hence there are at most $n$ choices for $b_{n-1}$ modulo $p$. It follows that the proportion of $b\in(\Z/p^e\Z)^{n-2}$ in the sum defining $\wtilde j_{A,C}$ for which $F_{A,b,C}$ is inseparable modulo $p$ is $O_n(p^{-1})$. Hence, applying the bound from \cref{lemma:jR_bound} in the inseparable cases, we obtain \begin{align*}
        \wtilde j_{A,C}(p^e)\ll_n(e+1)^n + p^{-1}(e+1)^np^{e - \lceil e/n^2\rceil},
    \end{align*}
    and the claim follows.
\end{proof}
For $A,C\in\prod_{q\notin S}\Z_q$ let  $\DD^S(A,C) = \prod_{q\notin S}\DD_q(A_q,C_q)$.
\begin{corollary}\label{corollary:LRtilde_truncation}
    Uniformly in $A,C\in\prod_{q\notin S}\Z_q$ and $T\geq1$ we have \begin{align*}
        \sum_{\substack{d\leq T\\(d, N)=1}}\frac{\wtilde \lambda_{A,C}(d)}{d} = \DD^S(A,C) + O_n(T^{-1/(2n^2)}).
    \end{align*}
    Moreover, the product defining $\DD^S(A,C)$ converges absolutely and uniformly.
\end{corollary}
\begin{proof}
    Let $\sigma = 1 - 1/(2n^2)$ and let $q\notin S$ with $C_q\in \Z_q^\times$. By the lemma we have \begin{align*}
        \sum_{e=1}^\infty \frac{\fabs{\wtilde \lambda_{A,C}(q^e)}}{q^{e\sigma}} &= \sum_{e=1}^\infty \frac{\fabs{\wtilde j_{A,C}(q^{e}) - \wtilde j_{A,C}(q^{e-1})}}{q^{e\sigma}}\\
        &\leq\frac{\fabs{\wtilde j_{A,C}(q^1) - \wtilde j_{A,C}(q^{0})}}{q^{\sigma}} + \frac{\wtilde j_{A,C}(q^1)}{q^{2\sigma}} + (1+q^{-\sigma})\sum_{e = 2}^\infty \frac{\wtilde j_{A,C}(q^e)}{q^{e\sigma}}\\
        &\ll_n q^{-1-\sigma} + q^{-2\sigma} + (1+q^{-\sigma})\sum_{e = 2}^\infty(e+1)^nq^{-1-\frac12\lceil e/n^2\rceil}\\
        &\ll_n q^{-3/2}.
    \end{align*}
    Multiplicativity of $d\mapsto\wtilde \lambda_{A,C}(d)$ then immediately gives that $\sum_{\substack{d=1\\(d,N)=1}}^\infty\frac{\wtilde \lambda_{A,C}(d)}{d^\sigma}$ is absolutely and uniformly (in $A,C$) convergent. The claim follows.
\end{proof}

\begin{lemma}\label{lemma:DAC_density}
    Let $v$ be any place of $\Q$. On $\GL_n(\Q_v)$ define $f_v(g) = \one_{\det g>0}f(\bar g)$ if $v = \infty$ and $f_v=\one_{\GL_n(\Z_p)}$ if $v = p$. Then \begin{align*}
    \int_{\O_v\times U_v}\phi(A,C)\DD_v(A,C)\mathrm dA\mathrm d^\times C = \int_{\GL_n(\Q_v)}\phi(\tr g, \det g) f_v(g)\mathrm dg,    
\end{align*}
for every compactly supported smooth function $\phi$ on $\O_v\times U_v$.
\end{lemma}
\begin{proof}
    This follows essentially from a similar computation to the one in \cite{AchGorECRMOI} in the case of $\GL_2$.

    Let $G = \GL_n(\Q_v), \fg = \fgl_n(\Q_v)$, and let $X\in \fg$ be regular semisimple. Let $T=T_X$ be the centralizer of $X$ in $G$. All absolute values refer to the $v$-adic absolute value on $\Q_v$.

    Let $\omega_G (g)= (\det g)^{-n}\bigwedge_{i,j=1,\dots,n}\mathrm d g_{ij}$ on $G$. Over a field where $T$ splits with coordinates $z_1,\dots,z_n$ (corresponding to an identification with $\G_m^n$) define on $T$ the volume form $\omega_T = \bigwedge_{i=1,\dots,n}\frac{\mathrm dz_i}{z_i}$ (which may not be defined over $\Q_v$, and may depend on the basis, but the induced measure $\abs{\omega_T}$ does not, which is all that matters for us). Let $\omega_{T\backslash G}$ be the induced form on $T\lquot G$. 

    On $\fg$ define the form $\omega_\fg(X) = \bigwedge_{i,j=1,\dots,n}\mathrm dX_{ij}$. Let $\A_G = \Q_v^n$ and $\omega_{\A_G}(a) = \bigwedge_{i=1}^n\mathrm da_i$ on it. We identify the set of characteristic polynomials via their coefficients with $\A_G$ and let $\fc : \fg\to \A_G$ be the map that takes a matrix to its characteristic polynomial (the Chevalley map for $\GL_n$). We may identify $T\lquot G$ with the subset $\fc^{-1}(\fc(X))$ via $Tg\mapsto g^{-1}Xg$. If $a\in \A_G$, as before let the corresponding monic characteristic polynomial be $F_a$ and write $\gamma_a\in \fg$ for its companion matrix. Note that for almost all $a\in \A_G$, $F_a$ is separable, and so $\gamma_a$ is regular semisimple.
    
    For a top form $\omega$ write $\abs\omega$ for the induced measure. Then \cite[(24) and Proposition 3.9]{GorOINM} and \cite[(3.30)]{FLNTF} give that for $h\in C_c^\infty(\fg)$, we have the formula\begin{align*}
        \int_\fg h(X)\abs{\omega_\fg(X)} = \int_{\A_G}\abs{\disc F_a}^{1/2}\int_{T_{\gamma_a}\backslash G}h(g^{-1}\gamma_ag)\fabs{\omega_{T_{\gamma_a}\backslash G}(g)}\abs{\omega_{\A_G}(a)}.
    \end{align*} 
    Extend $f_v$ by $0$ to $\fg$ (viewing $G$ as a subset of $\fg$). Let $\phi\in C_c^\infty(\O_v\times U_v)$ and also extend it by $0$ to $\Q_v\times\Q_v$. Applying the formula with $h(X) = \phi(\tr X, \det X)f_v(X)\abs{\det X}^{-n}$, which is smooth and compactly supported on $\fg$, we obtain:\begin{align*}
        &\int_\fg \phi(\tr X, \det X)f_v(X)\abs{\det X}^{-n}\abs{\omega_\fg(X)} \\
        &= \int_{\A_G}\abs{\disc F_a}^{1/2}\phi(a_1,a_n)\abs{a_n}^{-n}\int_{T_{\gamma_a}\backslash G}f_v(g^{-1}\gamma_ag)\fabs{\omega_{T_{\gamma_a}\backslash G}(g)}\abs{\omega_{\A_G}(a)}.
    \end{align*}
    Now first consider the case $v=\infty$. Assume $a_n>0$. Let $x = (a_ia_n^{-i/n})_{i=1,\dots,n-1}$. We note that the measure $\abs{\omega_T}$ on a torus $T\subset\GL_n(\R)$ coincides with the measure determined in \cref{section:measures}. Then using our previous notation, by \ref{theta_f_scaling} we have \begin{align*}
        &\abs{\disc F_a}^{1/2}\abs{a_n}^{-n}\int_{T_{\gamma_a}\backslash G}f_v(g^{-1}\gamma_ag)\fabs{\omega_{T_{\gamma_a}\backslash G}(g)}\\
        &=\abs{a_n}^{-(n+1)/2}\theta_f(x).
    \end{align*}
    Changing variables in the middle coefficients gives\begin{align*}
        &\int_{\A_G}\abs{\disc F_a}^{1/2}\phi(a_1,a_n)\abs{a_n}^{-n}\int_{T_{\gamma_a}\backslash G}f_v(g^{-1}\gamma_ag)\fabs{\omega_{T_{\gamma_a}\backslash G}(g)}\abs{\omega_{\A_G}(a)}\\
         &= \int_{\A_G}\one_{a_n>0}\phi(a_1,a_n)\abs{a_n}^{-(n+1)/2}\theta_f(a_1a_n^{-1/n}, \dots,a_{n-1}a_n^{-(n-1)/n})\abs{\omega_{\A_G}(a)}\\
         &=\int_{\R\times\R_{>0}}\phi(A, C)\abs{C}^{-(n+1)/2}\abs{C}^{\sum_{i=2}^{n-1}i/n}I_f(A/C^{1/n})\mathrm d(A,C)\\
         &=\int_{\R\times\R_{>0}}\phi(A, C)\abs{C}^{-1/n}I_f(A/C^{1/n})\mathrm dA\mathrm d^\times C.
    \end{align*}
    The claim follows immediately from this and the definition of $\DD_\infty(A,C)$.

    Now take $v = p$. The inner integral is the orbital integral studied in \cite{YunOIDZF}, except for the measure normalization. It vanishes unless $a\in \Z_p^{n-1}\times\Z_p^\times$, so we assume this and also that $F_a$ is separable. In this case we may replace $\one_{\GL_n(\Z_p)}$ by $\one_{\fg(\Z_p)}$. Write $G(\Z_p) = \GL_n(\Z_p)$ and $T^c$ for the maximal compact subgroup of a torus $T$. If we write $R = \Z_p[\gamma_a]$, then by \cite[Corollary 4.6]{YunOIDZF} \begin{align*}
        \int_{T_{\gamma_a}\backslash G}\one_{\fg(\Z_p)}(g^{-1}\gamma_ag)\fabs{\omega_{T_{\gamma_a}\backslash G}(g)}&= \frac{\vol(G(\Z_p), \abs{\omega_G})}{\vol(T_{\gamma_a}^c, \fabs{\omega_{T_{\gamma_a}}})}O_{\gamma_a}(\one_{\fg(\Z_p)}) = \frac{\vol(G(\Z_p), \abs{\omega_G})}{\vol(T_{\gamma_a}^c, \fabs{\omega_{T_{\gamma_a}}})}\wtilde J_R(1).
    \end{align*}
    Here recall that if we write $L=R\otimes_{\Z_p}\Q_p$ as a product of fields and let $f_1,\dots,f_k$ denote their residue degrees, then $\wtilde J_R(1) = [\O_L:R]\prod_{i=1}^k(1-p^{-f_i})J_R(1)$. It is easily seen (see e.g.\ \cite[Example 2.8, Theorem 2.9]{GorOINM}) that \begin{align*}
        \vol(T_{\gamma_a}^c, \fabs{\omega_{T_{\gamma_a}}})=\abs{\disc(\O_L)}^{1/2}\prod_{i=1}^k(1-p^{-f_i}).
    \end{align*}
    Therefore, \begin{align*}
        \abs{\disc F_a}^{1/2}\int_{T_{\gamma_a}\backslash G}\one_{\fg(\Z_p)}(g^{-1}\gamma_ag)\fabs{\omega_{T_{\gamma_a}\backslash G}(g)} = \vol(G(\Z_p), \abs{\omega_G})J_R(1).
    \end{align*}
    First note that the bound shown in \cref{lemma:jR_bound} implies that $\sum_{e=0}^\infty\frac{\lambda_{A,b,C}(p^e)}{p^e}$ converges absolutely and that the convergence is uniform in $A,b,C$. Then \begin{align*}
        \DD_p(A, C) = \sum_{e=0}^\infty\frac{\wtilde \lambda_{A,C}(p^e)}{p^e} = \int_{\Z_p^{n-2}}L_{R_{A,b,C}}(1)\mathrm db = (1-p^{-1})\int_{\Z_p^{n-2}}J_{R_{A,b,C}}(1)\mathrm db.
    \end{align*}
    Finally, recall that on $\Z_p^\times$, $\mathrm dC = (1-p^{-1})\mathrm d^\times C$. The claim follows.
\end{proof}

\begin{corollary}\label{corollary:DAC_lim}
    For any prime $p$ and $A\in\Z_p, C\in \Z_p^\times$, we have \begin{align*}
    \DD_p(A, C) = \lim_{h\to\infty}p^h\frac{\#\{g\in \GL_n(\Z/p^h\Z)\mid \tr g = A\bmod p^h,\, \det g = C\bmod p^h\}}{\#\SL_n(\Z/p^h\Z)}.
\end{align*}
\end{corollary}
\begin{proof}
   Fix $A_0\in\Z_p,C_0\in\Z_p^\times$. It follows from \cref{lemma:DAC_density} that \begin{align*}
        &p^{2h}\int_{(A_0+p^h\Z_p)\times(C_0 + p^h\Z_p)}\DD_p(A,C)\mathrm d(A,C) \\
        &= p^{2h}(1-p^{-1})\vol(\{g\in \GL_n(\Z_p)\mid \tr g\equiv A_0\bmod p^h,\, \det g \equiv C_0\bmod p^h\})\\
        &=p^h\frac{\#\{g\in \GL_n(\Z/p^h\Z)\mid \tr g= A_0\bmod p^h, \, \det g = C_0\bmod p^h\}}{\#\SL_n(\Z/p^h\Z)}.
    \end{align*}
    Taking the limit as $h\to\infty$ gives the claim by continuity of $\DD_p$.
\end{proof}

We compute $\DD_p(A,C)$ more explicitly in a special case:

\begin{lemma}\label{lemma:DAC_computation}
    Let $A\in\Z_p, C\in\Z_p^\times$. Let $T_p(A,C)$ denote the number of tuples $(x_1,\dots,x_n)\in(\F_p^\times)^n$ such that $\sum_{i=1}^nx_i = A\bmod p$ and $\prod_{i = 1}^nx_i = C\bmod p$. If $A^n\not\equiv n^nC\bmod p$, then \begin{align*}
        \DD_p(A, C) = 1 + \frac{pT_p(A,C) - (p - 1)^{n-1}}{\prod_{j = 2}^n(p^j-1)}.
    \end{align*}
\end{lemma}
\begin{proof}
    Consider the map $\Phi : \GL_n(\Z_p) \to \Z_p\times \Z_p^\times$ given by $g\mapsto (\tr g, \det g)$. Let $g\in \GL_n(\Z_p)$ be any matrix with $\tr g \equiv A\bmod p, \det g \equiv C\bmod p$. For any $h\in M_n(\Z_p)$ the differential is \begin{align*}
        d\Phi_g(h) = (\tr h, (\det g)\tr(g^{-1}h)).
    \end{align*}
    In particular $d\Phi_g\otimes \F_p : M_n(\F_p) \to \F_p^2$ is surjective as long as $g\not\equiv cI\bmod p$ for any $c$, and our assumption on $A,C$ guarantees this. Hence, by Hensel's lemma any matrix $g\in \GL_n(\Z/p\Z)$ with $\tr g = A\bmod p, \det g = C\bmod p$ has $p^{(h-1)(n^2-2)}$ lifts to $\GL_n(\Z/p^h\Z)$ satisfying the same congruences modulo $p^h$. By \cref{corollary:DAC_lim}, we obtain \begin{align*}
        \DD_p(A, C) = p\frac{\#\{g\in \GL_n(\Z/p\Z)\mid \tr g = A\bmod p,\, \det g = C\bmod p\}}{\#\SL_n(\Z/p\Z)}.
    \end{align*}
    Substituting the count for these matrices from \cite[Lemma 1.5]{WanNTKS} then gives the claim.
\end{proof}
A similar Hensel lemma argument shows that as long as $A^n\ne n^n C$, the sequence on the right hand side of \cref{corollary:DAC_lim} is eventually constant.

\section{Proof of \cref{theorem:pointwise_murmuration}}

To prove \cref{theorem:pointwise_murmuration}, note first that by \cref{theorem:numerator_trace}, we have
\begin{align*}
    \sum_{\pi\in\FF_{a,S}}h_f(\pi_\infty)\overline{\epsi(\pi)}\sqrt P\lambda_P(\pi)= n\frac{\sqrt{X_a}}{N}\sum_{r\in \Z}c_N(r)\sqrt P\sideset{}{^*}\sum_{s\in\Z^{n-2}}\theta_f(x_{r,s}^P)L^S_{R_{N^mr, Bs,N^eP}}(1).
\end{align*}
Recall the star restricts the sum to those $s$ for which the polynomial $F_{N^mr, Bs, N^eP}$ is irreducible modulo every $p\in S_0$. Also $x_{r,s}^P = \left(\frac{N^mr}{(N^eP)^{1/n}}, \left(\frac{B_is_i}{(N^eP)^{i/n}}\right)_{2\leq i<n}\right)$ and $X = X_a = N^a = N^{(m+1)n-e}$. To compute this average, we first replace $\theta_f$ by the indicator of a rectangle, and then do an approximation argument. We write \begin{align*}
    A = N^mr,\qquad C = N^eP, \qquad H_i = \frac{C^{i/n}}{B_i},\qquad H = \prod_{i=2}^{n-1}H_i.
\end{align*}
In this notation $x^P_{r,s} = (AC^{-1/n}, (s_i/H_i)_{2\leq i<n})$.

Recall from \cref{section:results} that for any prime $p$ with $p\nmid nC$, we let \begin{align*}
    \rho_p(C) =\frac{\#\{b\in \F_p^{n-2}:\text{$F_{0, b, C}$ irreducible modulo $p$}\}}{p^{n-2}}.
\end{align*}

\begin{lemma}\label{lemma:rectangle_average}
    Let $\BB = \prod_{i=2}^{n-1}J_i$ be a half-open rectangle in $\R^{n-2}$ and $M>0$. Then uniformly in $a,r$ with $\abs A\leq MC^{1/n}$, for primes $P\notin S$ we have \begin{align*}
        \frac{1}{H}\sideset{}{^*}\sum_{\substack{s\in\Z^{n-2}\\ (s_i/H_i)\in \BB}}L^S_{R_{A, Bs,C}}(1) = \vol(\BB)\DD^S(A,C)\prod_{p\in S_0}\rho_p(C) + O_{\BB, S, n, M,\epsi}(P^{-1/(4n^3)+\epsi}).
    \end{align*}
\end{lemma}
\begin{proof}
    For $s\in \Z^{n-2}$ with $(s_i/H_i)_{2\leq i<n}\in\BB$ let $F = F_{A, Bs, C}$ and $R = R_{A,Bs,C}$. The coefficient of $t^{n-i}$ in $F$ is $O_{\BB, S, n, M}(P^{i/n})$, which implies that $\abs{\disc R} = \abs{\disc F}\ll_{\BB,S,n,M}P^{n-1}$. Let $1\leq T< \min(H_2,P)$, to be chosen later.
    
    Let $N_0 = \prod_{p\in S_0}p$. Then for a fixed $d\leq T$ with $(d,N)=1$, by \cref{lemma:lambda_mod_n} we may write 
    \begin{align*}
        &\frac{1}{H}\sideset{}{^*}\sum_{\substack{s\in\Z^{n-2}\\ (s_i/H_i)\in \BB}}\lambda_{A, Bs, C}(d) =\sideset{}{^*}\sum_{b\in(\Z/dN_0\Z)^{n-2}}\lambda_{A, Bb, C}(d)\frac{1}{H}\sum_{\substack{s\in\Z^{n-2}\\ (s_i/H_i)\in \BB\\s\equiv b\bmod dN_0}}1.
    \end{align*}
    We have \begin{align*}
        \frac{1}{H}\sum_{\substack{s\in\Z^{n-2}\\ (s_i/H_i)\in \BB\\s\equiv b\bmod dN_0}}1&=\prod_{i=2}^{n-1}\left(\frac{\vol J_i}{dN_0} + O(1/H_i)\right)\\
        &= \frac{1}{(dN_0)^{n-2}}\left(\vol \BB + O_{\BB, S, n}\left(\frac{d}{H_2}\right)\right).
    \end{align*}
    Note that since $d\leq T<P$ and $C = N^eP$, $(d,N)=1$ implies $(d,NC)=1$. Then\begin{align*}
        \frac{1}{H}\sideset{}{^*}\sum_{\substack{s\in\Z^{n-2}\\ (s_i/H_i)\in \BB}}\lambda_{A, Bs, C}(d) =\wtilde\lambda_{A,C}(d)\vol(\BB)\prod_{p\in S_0}\rho_p(C) + O_{\BB, S, n}\left(\frac{d^2}{H_2}\right).
    \end{align*}
    Here the extra factor of $d$ in the error term comes from the bound $\abs{\lambda_{A, Bb, C}(d)}\ll_nd$ (which follows from the proof of \cref{corollary:LR_truncation}). For any $s$ in the above sum, \cref{corollary:LR_truncation} gives \begin{align*}
        L_R^S(1) = \sum_{\substack{d\leq T\\(d, N)=1}}\frac{\lambda_{A, Bs, C}(d)}{d} + O_{\BB, S, n, M,\epsi}(P^{\epsi} T^{-1/(2n^2)+\epsi}).
    \end{align*}
    Note that \begin{align*}
        \frac{1}{H}\sum_{\substack{s\in\Z^{n-2}\\ (s_i/H_i)\in \BB}}P^{\epsi} T^{-1/(2n^2)+\epsi}\ll_{\BB, S,n}P^{\epsi} T^{-1/(2n^2)+\epsi}.
    \end{align*}
    Therefore, putting these things together and using \cref{corollary:LRtilde_truncation} gives \begin{align*}
        &\frac{1}{H}\sideset{}{^*}\sum_{\substack{s\in\Z^{n-2}\\ (s_i/H_i)\in \BB}}L^S_{R_{A, Bs,C}}(1) \\
        &= \sum_{\substack{d\leq T\\(d, N)=1}}\frac{1}{d}\sideset{}{^*}\sum_{b\in(\Z/dN_0\Z)^{n-2}}\lambda_{A, Bb, C}(d)\frac{1}{H}\sum_{\substack{s\in\Z^{n-2}\\ (s_i/H_i)\in \BB\\s\equiv b\bmod dN_0}}1 \\
        &\hspace{2em}+ O_{\BB, S, n, M,\epsi}(P^{\epsi} T^{-1/(2n^2)+\epsi})\\
        &=\Big(\prod_{p\in S_0}\rho_p(C)\Big) (\vol \BB)\sum_{\substack{d\leq T\\(d,NC)=1}}\frac{\wtilde\lambda_{A,C}(d)}{d} + O_{\BB, S, n, M,\epsi}\left(P^{\epsi} T^{-1/(2n^2)+\epsi} + \frac{T^2}{H_2}\right)\\
        &=\Big(\prod_{p\in S_0}\rho_p(C)\Big) (\vol \BB)\DD^S(A,C) + O_{\BB, S, n, M,\epsi}\left(P^{\epsi} T^{-1/(2n^2)+\epsi} + \frac{T^2}{H_2} + T^{-1/(2n^2)}\right).
    \end{align*}
    Then for the error term note that $H_2 = P^{2/n}N^{2e/n}/B_2$ and take $T = P^{1/(2n)}$.
\end{proof}

\begin{lemma}\label{lemma:riemann_average}
    Let $\Theta:\R\times\R^{n-2}\to\C$ be a bounded and compactly supported function. Assume that for every $u\in \R$, $\Theta$ is continuous at $(u,v)$ for almost every $v\in \R^{n-2}$. Let $M>0$. Then as $P\to\infty$, uniformly in $u\in\R$, $a\in\Z_{>n}^S$, $r\in\Z$ with $\abs A\leq MC^{1/n}$, we have\begin{align*}
        &\frac{1}{H}\sideset{}{^*}\sum_{s\in\Z^{n-2}}L^S_{R_{A, Bs,C}}(1)\Theta\Big(u, \left(\frac{s_i}{H_i}\right)_{2\leq i<n}\Big) \\
        &= \DD^S(A,C)\prod_{p\in S_0}\rho_p(C)\int_{\R^{n-2}}\Theta(u,v)\mathrm dv + o_{\Theta, S, n, M}(1).
    \end{align*}
\end{lemma}
\begin{proof}
    The key is that $L_R^S(1)>0$. The result then follows from approximating $\Theta$ from below and above by linear combinations of indicators of rectangles. Indeed, we may assume that $\Theta$ is real-valued. For any $\delta>0$, cover the support of $\Theta$ using finitely many disjoint rectangles $I\times \BB\subset \R\times\R^{n-2}$ of diameter $<\delta$. Define the functions $\Theta_\delta^-,\Theta_\delta^+$ by taking the infimum and supremum of $\Theta$ on each rectangle, respectively. Extend them by $0$ outside the union of these rectangles. We claim that \begin{align*}
        \sup_{u\in \R}\int_{\R^{n-2}}(\Theta^+_\delta(u,v)-\Theta^-_\delta(u,v))\mathrm dv \to0,
    \end{align*}
    as $\delta\searrow0$. Assuming this, we can show the lemma: For any $\epsi>0$ choose $\delta>0$ so that the above supremum is less than $\epsi$. Then, since $L_R^S(1)>0$, we get from \cref{lemma:rectangle_average} for large enough $P$, and uniformly in $u,a,r$, that\begin{align*}
        &\DD^S(A,C)\prod_{p\in S_0}\rho_p(C)\int_{\R^{n-2}}\Theta^-_\delta(u,v)\mathrm dv - \epsi \\
        \leq\, &\frac{1}{H}\sideset{}{^*}\sum_{s\in\Z^{n-2}}L^S_{R_{A, Bs,C}}(1)\Theta\Big(u, \left(\frac{s_i}{H_i}\right)_{2\leq i<n}\Big)\\
        \leq\,& \DD^S(A,C)\prod_{p\in S_0}\rho_p(C)\int_{\R^{n-2}}\Theta^+_\delta(u,v)\mathrm dv + \epsi.
    \end{align*} 
    The lemma then follows since $\DD^S(A,C)\prod_{p\in S_0}\rho_p(C)\ll_{n}1$.

    It remains to prove the claim. Assume the claim is not true. Then by compactness of the support of $\Theta$, there are sequences $u_k,\delta_k$ with $\delta_k\searrow0$ and $u_k\to u\in\R$ for which $\int_{\R^{n-2}}(\Theta^+_{\delta_k}(u_k,v)-\Theta^-_{\delta_k}(u_k,v))\mathrm dv$ is bounded away from $0$. But for almost all $v$, we have $\Theta^\pm_{\delta_k}(u_k,v)\to\Theta(u,v)$ by assumption on $\Theta$, hence this contradicts dominated convergence.
\end{proof}
Recall $I_f(u) = \int_{\R^{n-2}}\theta_f(u, v)\mathrm dv$.
\begin{corollary}\label{corollary:final_prime_sum_average}
    Let $Y>0$ and put $z = P/X_a$. Then uniformly in $r\in\Z$ and primes $P\notin S$ with $z\leq Y$, as $X_a\to\infty$, \begin{align*}
        &\frac{\sqrt z}{H}\sideset{}{^*}\sum_{s\in\Z^{n-2}}\theta_f(x_{r,s}^P)L_{R_{N^mr, Bs,N^eP}}^S(1) \\&= \sqrt z\DD^S(N^mr, N^eP)\prod_{p\in S_0}\rho_p(N^eP)I_f\left(\frac{r}{Nz^{1/n}}\right) + o_{f, S, n, Y}(1).
    \end{align*}
\end{corollary}
It would not be too difficult to make this (and therefore \cref{theorem:pointwise_murmuration}) effective, but we content ourselves with only the qualitative result.
\begin{proof}
    Since $\theta_f$ is compactly supported there is $M_f>0$ such that $\theta_f(u, v) = 0$ whenever $\abs u>M_f$. Noting that the first component of $x_{r,s}^P$ is $\frac{A}{C^{1/n}}$, we get that if $\abs A>M_fC^{1/n}$, both sides of the equation vanish. Therefore assume that $\abs A\leq M_fC^{1/n}$. Then apply the previous lemma with $\Theta = \theta_f$ and $M = M_f$. By the proof of \cref{lemma:If_continuous}, $\theta_f$ satisfies the conditions of the previous lemma. Note that $(N^eX_a)^{1/n} = N^mN$. Then by \cref{lemma:riemann_average}, \begin{align*}
        \frac{1}{H}\sideset{}{^*}\sum_{s\in\Z^{n-2}}\theta_f(x_{r,s}^P)L^S_{R_{N^mr, Bs,N^eP}}(1) &=\frac{1}{H}\sideset{}{^*}\sum_{s\in\Z^{n-2}}L^S_{R_{N^mr, Bs,N^eP}}(1)\Theta\Big(\frac{r}{Nz^{1/n}}, \left(\frac{s_i}{H_i}\right)_{2\leq i<n}\Big) \\
        &= \DD^S(N^mr,N^eP)\prod_{p\in S_0}\rho_p(N^eP)I_f\left(\frac{r}{Nz^{1/n}}\right) + R(a,P,r),
    \end{align*}
    where $R(a,P,r) = o_{f, S, n}(1)$ as $P\to\infty$, uniformly in $a,r$. If $P$ stays bounded, then both sides remain bounded uniformly in $a,r$. Hence, $R(a,P,r)\ll_{f, S, n}1$. If we multiply both sides by $\sqrt{P/X_a}$, we obtain $\sqrt z R(a,P,r) = o_{f, S, n, Y}(1)$ for $P>X_a^{1/2}$ and $\sqrt z R(a,P,r) = O_{f, S, n}(X_a^{-1/4})$ for $P\leq X_a^{1/2}$, as $X_a\to\infty$. The claim follows.
\end{proof}
To finish the proof of \cref{theorem:pointwise_murmuration} we note the following scaling invariance:
\begin{lemma}\label{lemma:Dq_scale_invariance}
    Let $q\notin S$ be a prime. For $A, C\in\Z_q,t\in\Z_q^\times$ we have \begin{align*}
        \DD_q(tA,t^nC) = \DD_q(A,C).
    \end{align*}
\end{lemma}
Conceptually, this is simply a consequence of the local orbital integrals being defined on $\PGL_n(\Q_q)$.
\begin{proof}
    For $b\in \Z_q^{n-2}$ write $t\cdot b = (t^ib_i)_{2\leq i<n}$. Then we have \begin{align*}
        F_{tA,t\cdot b, t^nC}(T) = t^nF_{A,b,C}(T/t),
    \end{align*}
    hence $\Z_q[T]/(F_{tA,t\cdot b, t^nC}) \cong \Z_q[T]/(F_{A,b, C})$. Therefore the two rings have the same number of ideals for any index, and so $\lambda_{tA,t\cdot b, t^nC}(q^h) = \lambda_{A,b, C}(q^h)$ for all $h\geq0$. Since $b\mapsto t\cdot b$ is a bijection on $(\Z/q^h\Z)^{n-2}$, we obtain $\wtilde\lambda_{tA,t^nC}(q^h) = \wtilde\lambda_{A, C}(q^h)$.
\end{proof}
\begin{lemma}\label{lemma:rhop_scale_invariance}
    Let $p\ne n$ be a prime. Then $\rho_p(c^nd) = \rho_p(d)$ for any $c,d\in\F_p^\times$.
\end{lemma}
\begin{proof}
    Apply the same scaling argument as in the previous proof which permutes the tuples modulo $p$.
\end{proof}
For a prime $p\ne n$ recall that we defined \begin{align*}
    \overline\rho_p =\frac{1}{p-1}\sum_{c\in\F_p^\times}\rho_p(c) =\frac{1-p^{1-n}}{n(1-p^{-1})},
\end{align*}
and $\WW_p:\Q_p^\times\to\R$ by \begin{align*}
    \WW_p(x) = \begin{cases}
        \frac{\rho_p(p^{-v_p(x)}x\bmod p)}{\overline\rho_p}&\text{if $v_p(x)\equiv0\bmod n$},\\
        1&\text{otherwise}.
    \end{cases}
\end{align*}
Note that by \cref{lemma:rhop_scale_invariance}, this is well-defined modulo $(\Q_p^\times)^n$ and for $p\in S$ we have \begin{align*}
    \WW_p(P/X_a) = \begin{cases}
        \frac{\rho_p(N^eP)}{\overline\rho_p}&\text{if $p\in S_0$},\\
        1&\text{if $p\in S_+$.}
    \end{cases}
\end{align*}

We can now finish the proof of \cref{theorem:pointwise_murmuration}. Let $z = P/X_a$. Fix $Y>0$ and assume $z\leq Y$. Let $\beta = (n-1)/2-1/n$. Let $w_0 = \prod_{p\in S_0}\overline\rho_p$. Recall that $X = X_a=N^{(m+1)n-e}$ and \begin{align*}
    H = \prod_{i=2}^{n-1}\frac{(N^eP)^{i/n}}{N^{\lceil ie/n\rceil}} = (N^eP)^\beta\prod_{p\in S_+}p^{-(n-1)(e_p+1)/2 + 1} = P^\beta\prod_{p\in S_+}p^{-(n-3)/2-e_p/n}.
\end{align*}
Then by \cref{lemma:Dq_scale_invariance}, we get $\DD_q(N^mr,N^eP) = \DD_q(r/N, z)$ for any $q\notin S$. Combining \cref{corollary:final_prime_sum_average} and \cref{theorem:numerator_trace}, we obtain \begin{align*}
    &\frac{1}{XHw_0}\sum_{\pi\in\FF_{a,S}}h_f(\pi_\infty)\overline{\epsi(\pi)}\sqrt P\lambda_P(\pi)\\
    &=\frac{n\sqrt z}{NHw_0}\sideset{}{^*}\sum_{r\in \Z, s\in\Z^{n-2}}\theta_f(x_{r,s}^P)L^S_{R_{N^mr, Bs, N^eP}}(1)c_N(r)\\
    &=\frac{nz^{1/2+1/n}}{N}\Big(\prod_{p\in S}\WW_p(z)\Big)\sum_{r\in \Z}c_N(r)\DD^S(r/N, z)\DD_\infty(r/N, z) + o_{f, Y, S, n}(1).
\end{align*}
Here note that for the last equality we used that since $\theta_f$ has compact support, there is a constant $M_f$ (as in the proof of \cref{corollary:final_prime_sum_average}) such that for fixed $S, f$, only $r\in\Z$ with $\abs r\leq NM_fY^{1/n}$ can contribute.

On the other hand, by \cref{theorem:denominator_trace}, as $X=X_a\to\infty$, we obtain for the denominator \begin{align*}
    &\frac{1}{XHw_0}\sum_{\pi\in\FF_{a,S}}h_f(\pi_\infty) \\
    &= \frac{1}{XH}(Vf(1) + o_{f,S,n}(1))X^{\beta+1} \prod_{p\in S_+}p^{-(n-3)/2-e_p/n}\prod_{p\in S}\prod_{j = 1}^{n}(1 - p^{-j})\\
    &=z^{-\beta}(Vf(1)+o_{f,S,n}(1))\prod_{p\in S}\prod_{j = 1}^{n}(1-p^{-j}).
\end{align*}
Note that \begin{align*}
    \frac{ z^{1/2+1/n}}{z^{-\beta}} = z^{n/2}, \quad \frac{n}{NVf(1)\prod_{p\in S}\prod_{j = 1}^n(1-p^{-j})} = B_f.
\end{align*}
Combining everything gives the result.

We also note that if we write $y = (t,u)\in\XX_S$, then by the compact support of $I_f$, only $r\in\Z$ with $\abs r\leq NM_ft^{1/n}$ can contribute to the sum defining $\MM^{\mathrm{adelic}}_f(t, u)$. By continuity of $I_f$ and the other factors, it follows that $\MM^{\mathrm{adelic}}_f$ is continuous. We also obtain that for sufficiently small $t>0$, only $r = 0$ contributes, so \begin{align*}
    \abs{\MM^{\mathrm{adelic}}_f(t,u)}\ll_{f,S,n} t^{n/2-1/n}
\end{align*}
uniformly in $u$, so that $\MM^{\mathrm{adelic}}_f$ extends continuously by $0$ to $t = 0$.

\section{Proof of \cref{theorem:avg_density}}
For any prime $p$ and $A\in \Z_p$ let \begin{align*}
    \overline\DD_p(A) = \int_{\Z_p^\times}\DD_p(A,C)\mathrm d^\times C.
\end{align*}
\begin{lemma}\label{lemma:DA_formula}
    For any prime $p$ we have \begin{align*}
        \overline\DD_p(A) = 1-\frac{p\one_{p\mid A}-1}{\prod_{j=1}^n(p^j-1)}.
    \end{align*}
\end{lemma}
\begin{proof}
    It follows from the proof of \cref{corollary:DAC_lim} that 
    \begin{align*}
        \overline\DD_p(A_0) = \lim_{h\to\infty}p^h\int_{A_0+p^h\Z_p}\overline\DD_p(A)\mathrm dA = \lim_{h\to\infty}p^h\frac{\#\{g\in \GL_n(\Z/p^h\Z)\mid \tr g= A_0\bmod p^h\}}{\#\GL_n(\Z/p^h\Z)}.
    \end{align*}
    Any matrix $\wtilde g\in \GL_n(\Z/p\Z)$ with $\tr \wtilde g = A_0\bmod p$ has exactly $p^{-(h-1)}\#M_{n}(p\Z/p^h\Z)$ lifts $g$ to $\GL_n(\Z/p^h\Z)$ with $\tr g = A_0\bmod p^h$. Next note that $\#M_{n}(p\Z/p^h\Z) = \frac{\#\GL_n(\Z/p^h\Z)}{\#\GL_n(\Z/p\Z)}$, so that we get \begin{align*}
        \overline\DD_p(A_0) = p\frac{\#\{g\in \GL_n(\Z/p\Z)\mid \tr g= A_0\bmod p\}}{\#\GL_n(\Z/p\Z)}.
    \end{align*}
    The number of invertible matrices over $\Z/p\Z$ with fixed trace can be computed in different ways. We refer to \cite[Theorem 3.1]{LiHuGS} or \cite[Proposition 1.10.15]{StaEC} for proofs, which then give the claim (using that $n$ is odd).
\end{proof}
Recall the measure $\mu_a$ on $\XX_S^\infty = \prod_{p\in S}\Q_p^\times / (\Q_p^\times)^n\times\prod_{q\notin S}\Z_q$ which was defined as the pushforward of Haar probability measure on $\what \Z^\times$ under $u\mapsto u/X_a$, where $X_a = \prod_{p\in S}p^{a_p}$. We may write it as $\mu_a = \bigotimes_p\mu_{a,p}$ where for $q\notin S$, $\mu_{a,q}$ is Haar probability measure on $\Z_q^\times$, and for $p\in S$, the measure $\mu_{a,p}$ on $\Q_p^\times / (\Q_p^\times)^n$ is the normalized counting measure on the subset of cosets of $p$-adic valuation congruent to $-a_p\bmod n$.
\begin{lemma}\label{lemma:Wp_avg}
    For every $p\in S$ and every $a$ we have \begin{align*}
        \int_{\Q_p^\times / (\Q_p^\times)^n}\WW_p(x)\mathrm d\mu_{a, p}(x) = 1.
    \end{align*}
\end{lemma}
\begin{proof}
    If $a_p\not\equiv0\bmod n$, then the result is clear since $\WW_p(x)=1$ for $x$ with $v_p(x)\not\equiv0\bmod n$. If $a_p\equiv0\bmod n$, we have \begin{align*}
        \int_{\Q_p^\times / (\Q_p^\times)^n}\WW_p(x)\mathrm d\mu_{a, p}(x) = \frac{1}{\#\F_p^\times\overline\rho_p}\sum_{c\in \F_p^\times}\rho_p(c)=1. 
    \end{align*}
\end{proof}

\cref{theorem:avg_density} is now almost immediate. We have \begin{align*}
    \MM_f(t) &= \int_{(\XX_S^\infty)^\times}\MM_f^{\mathrm{adelic}}(t, u)\mathrm du\\
    &=B_ft^{n/2}\sum_{r\in\Z}\DD_\infty(r/N, t)c_N(r)\int_{(\XX_S^\infty)^\times}\prod_{p\in S}\WW_p(u_p)\prod_{q\notin S}\DD_q(r/N, u_q)\mathrm du.
\end{align*}
The interchange of summation and integration is allowed by the local finiteness of the sum over $r$. By the uniform convergence of the Euler product shown in \cref{corollary:LRtilde_truncation}, we can factor the integral: \begin{align*}
    \int_{(\XX_S^\infty)^\times}\prod_{p\in S}\WW_p(u_p)\prod_{q\notin S}\DD_q(r/N, u_q)\mathrm du = \prod_{p\in S}\int_{\Q_p^\times / (\Q_p^\times)^n}\WW_p(u_p)\mathrm du_p\prod_{q\notin S}\int_{\Z_q^\times}\DD_q(r/N, u_q)\mathrm du_q.
\end{align*}
Here the measures are Haar probability measures on all groups. It follows from \cref{lemma:Wp_avg} that the integrals at $p\in S$ are all $1$ and that this is unchanged if $\mathrm du_p$ is replaced by $\mathrm d\mu_{a,p}(u_p)$ for any $a$. \cref{theorem:avg_density} then follows from \cref{lemma:DA_formula}.

\section{Proofs of \cref{theorem:avg_murmuration,theorem:small_prime_avg}}
We first show that the points $P/X_a\in \XX_S$ become ``equidistributed'' with respect to $\mathrm dt\otimes\mathrm d\mu_a$. This is not quite the usual notion of equidistribution since the measure varies with $a$, though it becomes the usual notion once we restrict the residue class of $a$ modulo $n$.
\begin{lemma}
    Fix $Y>0$ and $\frac12<\gamma\leq1$. Let $U\subset \XX_S^\infty$ be a nonempty compact open set and let $\Phi\in C(\R_{\geq0}\times \XX_S^\infty)$. Then uniformly for intervals $E\subset (0,Y)$ with $\abs E\geq X_a^{\gamma-1}$, as $X_a\to\infty$, we have \begin{align*}
        \frac{\log (X_a\sup E)}{X_a}\sum_{\substack{P/X_a\in E\times U\\\text{$P$ prime, $P\notin S$}}}\Phi(P/X_a) = \int_{E}\int_U\Phi(t, u)\mathrm d\mu_a(u)\mathrm dt + o_{Y, U, \Phi,\gamma}(\abs E).
    \end{align*}
\end{lemma}
\begin{proof}
    We prove the claim in the case $\Phi\equiv1$. The general case follows from applying this special case with arbitrary subrectangles of $E\times U$ and approximating a general $\Phi$ by step functions (using smaller $\frac12<\gamma'<\gamma$).

    We may assume that $U$ is of the form $U_{S}\times U^S$ where \begin{itemize}
        \item $U_S$ is a finite subset of $\prod_{p\in S}\Q_p^\times / (\Q_p^\times)^n$,
        \item $U^S$ is of the form $\prod_{q\notin S} (x + M\Z_q)$ for some fixed integers $x, M$ with $(M,N)=1$ and $(x, M) = 1$.
    \end{itemize}
    Indeed, a general compact open $U$ is a finite disjoint union of sets of the form $U_S\times U^S$ as above, except that $(x,M)>1$ is allowed. However, if $(x,M)>1$, then only primes dividing $M$ can contribute to the left side and $U_S\times U^S$ will have measure $0$ under $\mu_a$, so we can disregard these cases.

    For $p\in S$, the subgroup of classes in $\Q_p^\times/(\Q_p^\times)^n$ with valuation $\equiv0\bmod n$ is isomorphic to $\Z_p^\times/(\Z_p^\times)^n \cong \F_p^\times/(\F_p^\times)^n$ and it follows that there is a subset $B_a\subset (\Z/NM\Z)^\times$ such that for $P\nmid NM$, $(P/X_a)^\infty\in U$ if and only if $P\bmod NM\in B_a$. Indeed, we take \begin{align*}
        B_a = \{b\in (\Z/NM\Z)^\times : b\equiv xX_a\bmod M, ((b/X_a)_p)_{p\in S}\in U_S\}.
    \end{align*} 
    Let $\alpha = \inf E,\beta = \sup E$ and denote by $\Li$ the integral logarithm. Then by the prime number theorem in arithmetic progressions with GRH error term, \begin{align*}
        \sum_{\substack{P/X_a\in E\times U\\\text{$P$ prime, $P\notin S$}}}1 = \frac{\#B_a}{\varphi(NM)}(\Li(\beta X_a) - \Li(\alpha X_a)) + O_{N,M}(\sqrt{\beta X_a}\log(\beta X_a)).
    \end{align*}
    Note that $\mu_a(U) = \frac{\#B_a}{\varphi(NM)}$. Using $\Li(\beta X_a) - \Li(\alpha X_a) = \frac{X_a\abs E}{\log(X_a\beta)} + O\big(\frac{X_a\abs E}{\log^2(\beta X_a)}\big)$, we obtain \begin{align*}
        \frac{\log(X_a\beta)}{X_a}\sum_{\substack{P/X_a\in E\times U\\\text{$P$ prime, $P\notin S$}}}1 =\abs E\mu_a(U) + O_{N,M}\left(\frac{\abs E}{\log(\beta X_a)}\right) + O_{N,M}\left(\sqrt{\frac{\beta}{X_a}}\log^2(\beta X_a)\right).
    \end{align*}
    For the second error note that $\sqrt{\beta/X_a}\ll_YX_a^{-1/2}\ll \abs EX_a^{1/2-\gamma}$. 
    The claim follows.
\end{proof}
We note that for the case of $\abs E$ constant the GRH error term is not necessary, and the simple qualitative $o(\Li(\beta X_a))$ error term would suffice.

Both theorems now follow quickly. Applying the lemma to $\Phi \equiv1$ and to $\Phi = \MM_f^{\mathrm{adelic}}$, we obtain from \cref{theorem:pointwise_murmuration}, \begin{align*}
    \frac{\displaystyle\sum_{\substack{P/X_a\in E\times U\\\text{$P$ prime, $P\notin S$}}} \AA_f(a, P)}{\displaystyle\sum_{\substack{P/X_a\in E\times U\\\text{$P$ prime, $P\notin S$}}}1} &=\frac{\displaystyle\sum_{\substack{P/X_a\in E\times U\\\text{$P$ prime, $P\notin S$}}} (\MM_f^{\mathrm{adelic}}(P/X_a)+ o_E(1))} {\displaystyle\sum_{\substack{P/X_a\in E\times U\\\text{$P$ prime, $P\notin S$}}}1}\\
    &=
    \frac1{\abs E\mu_a(U)}\int_{E\times U}\MM_f^{\mathrm{adelic}}(t, u)\mathrm d\mu_a(u)\mathrm dt +o_{E, U}(1).
\end{align*}
This is \cref{theorem:avg_murmuration}. For \cref{theorem:small_prime_avg}, we apply the lemma with $E = [t, t + H/X_a]$, $U = \XX_S^\infty$, and obtain for $t\leq Y$\begin{align*}
        \frac{\displaystyle\sum_{\substack{X_at\leq P\leq X_at+H\\\text{$P$ prime, $P\notin S$}}}\AA_f(a,P)}{\displaystyle\sum_{\substack{X_at\leq P\leq X_at+H\\\text{$P$ prime, $P\notin S$}}}1} =\frac{X_a}{H}\int_{t}^{t+H/X_a}\MM_f(s)\mathrm ds+o_{Y, f,\gamma}(1).
    \end{align*}
Finally, note that by uniform continuity of $\MM_f$ on $[0,Y+1]$, \begin{align*}
    \frac{X_a}{H}\int_{t}^{t+H/X_a}\MM_f(s)\mathrm ds = \MM_f(t) +o_{Y}(1).
\end{align*}
The theorem follows.

\section{Proof of \cref{theorem:avg_density_asymptotic}}
Recall from \cref{theorem:avg_density} (using the definition of $\DD_\infty$ from \cref{section:local_density}) that $Q_{d} = \prod_{p\mid d}\prod_{j=1}^n(1-p^{-j})$ and \begin{align*}
    B_f^{-1}\MM_f(t) &= t^{n/2 - 1/n}\sum_{r\in \Z}c_N(r)I_f\left(\frac{r}{Nt^{1/n}}\right)\prod_{q\notin S} \left(1-\frac{c_q(r)}{q^{n(n+1)/2}Q_q}\right)\\
    &=t^{n/2 - 1/n}\sum_{\substack{d\geq1\\(d,N)=1}}\frac{\mu(d)}{d^{n(n+1)/2}Q_d}\sum_{r\in \Z}c_{Nd}(r)I_f\left(\frac{r}{Nt^{1/n}}\right).
\end{align*}
Write $e(x) = \exp(2\pi ix)$. We may expand $c_{Nd}(r) = \sum_{x\in (\Z/Nd\Z)^\times}e(xr/(Nd))$ as a Ramanujan sum. Swapping summation and applying Poisson summation to the inner sum $r$ gives\begin{align*}
    \sum_{r\in \Z}c_{Nd}(r)I_f\left(\frac{r}{Nt^{1/n}}\right) = Nt^{1/n}\sum_{\substack{k\in \Z\\ (k,Nd)=1}}\what I_f\left(\frac{kt^{1/n}}{d}\right),
\end{align*}
assuming that $\what I_f$ has sufficiently rapid decay, which will be justified by the subsequent computations. Let $\psi\in C_c^\infty(\R_{>0})$ with $\int_{\R_{>0}}\psi(C)\mathrm d^\times C = 1$. Applying \cref{lemma:DAC_density}, we obtain
\begin{align*}
    \what I_f\left(\xi\right) &= \int_{\R\times\R_{>0}} I_f(x)e(-x\xi)\psi(C)\mathrm dx\mathrm d^\times C = \int_{\R\times\R_{>0}} C^{-1/n}I_f(A/C^{1/n})e(-\xi A/C^{1/n})\psi(C)\mathrm dA\mathrm d^\times C\\
    &= \int_{\GL_n(\R)^+}f(g)e(-\xi\tr g/(\det g)^{1/n})\psi(\det g)\mathrm dg\\
    & = \int_{\SL_n(\R)}f(g)e(-\xi\tr g)\mathrm dg\int_{\R_{>0}}\psi(x^n)\mathrm d^\times x\\
    & = \frac1n\int_{\SL_n(\R)}f(g)e(-\xi\tr g)\mathrm dg.
\end{align*}
Here we equip $\SL_n(\R)$ with the Haar measure induced by $\SL_n(\R)\cong\PGL_n(\R)=\GL_n(\R)/\R^\times$. We may compute the asymptotics of this integral using the stationary phase method. The only critical point of $\SL_n(\R)\ni g\mapsto \tr g\in \R$ is $g = \id$. At this point the Hessian is the symmetric bilinear form $H:X,Y\mapsto \tr(XY)$ on $\fsl_n(\R)$, which is nondegenerate. To get the precise constants in the leading term we fix certain measures. On $\fgl_n(\R)$ take the Frobenius inner product $(X,Y)\mapsto \tr(XY^T)$. This induces an inner product on $\fsl_n(\R)$ and hence a scaling of Lebesgue measure on it. With respect to this inner product we see that $H$ is associated to the self-adjoint operator $X\mapsto X^T$. This operator has eigenvalues $1,-1$ with multiplicities $\frac{n(n+1)}{2}-1$ and $\frac{n(n-1)}{2}$, respectively. In particular the absolute determinant of $H$ in this metric is $1$ and the signature is $n-1$. Finally, we compute the density of Haar measure on $\SL_n(\R)$ with respect to the Lebesgue measure on $\fsl_n(\R)$ under the exponential map at the identity. Write $\mathrm dg = J(X)\mathrm dX$ in local exponential coordinates and consider the map $\Phi:\R\times\fsl_n(\R)\to\GL_n(\R)^+$ obtained by composing the maps $\R\times\fsl_n(\R)\to\R_{>0}\times\SL_n(\R)$ and $\R_{>0}\times\SL_n(\R)\to\GL_n(\R)^+$ given by exponentials and multiplication respectively. At the origin this has differential $(s,X)\mapsto s\id+X$, which has determinant $\sqrt n$ (since $\R\id$ and $\fsl_n(\R)$ are orthogonal in $\fgl_n(\R)$ and $\norm\id = \sqrt n$). On the other hand, by our normalization of Haar measures, the pullback of Haar measure on $\GL_n(\R)^+$ under $\Phi$ is locally given by $J(X)\mathrm ds\mathrm dX$. Hence $J(0) = \sqrt n$. Hence, if we apply the stationary phase formula \cite[(3.5.10)]{ZwoSCA}, we obtain \begin{align*}
    \what I_f(\xi) + \what I_f(-\xi) = \frac{2f(1)}{\sqrt n}\frac{\cos\left(2\pi n\xi + \frac{\pi(n-1)}{4}\right)}{\xi^{(n^2-1)/2}} + O_{f, n}(\xi^{-(n^2+1)/2}).
\end{align*}
By boundedness of $\what I_f$, we may replace the error bound by $O_{f, n}(\xi^{-(n^2-1)/2}\min(1,\xi^{-1}))$. Recall that we defined \begin{align*}
    \GG(x) = \sum_{\substack{d\geq 1\\ (d,N) = 1}}\frac{\mu(d)}{d^{(n+1)/2}Q_d}\sum_{\substack{k\geq1\\(k,Nd) = 1}}\frac{\cos\left(\frac{2\pi nkx}{d} + \frac{\pi(n-1)}{4}\right)}{k^{(n^2-1)/2}}.
\end{align*}
We then obtain \begin{align*}
    &\abs{B_f^{-1}\MM_f(t) - \frac{2Nf(1)}{\sqrt n}t^{1/(2n)}\GG(t^{1/n})}\\
    &\ll_{f, S, n}t^{1/(2n)}\sum_{\substack{d\geq1\\(d,N)=1}}\frac{1}{d^{(n+1)/2}Q_d}\sum_{\substack{k\geq1\\ (k,Nd)=1}}k^{-(n^2-1)/2}\min(1,(kt^{1/n}/d)^{-1})\\
    &\ll t^{1/(2n)}\sum_{\substack{d\geq1\\(d,N)=1}}\frac{1}{d^{(n+1)/2}Q_d}\min(1,d/t^{1/n}).
\end{align*}
Next note that $Q_d^{-1}\ll_\epsi d^\epsi$ for every $\epsi>0$. Hence, if $n\geq5$ we can simply bound $\min(1,d/t^{1/n})\leq d/t^{1/n}$ and obtain that this is $\ll t^{-1/(2n)}$. For $n = 3$, we write \begin{align*}
    t^{1/6}\sum_{\substack{d\geq1\\(d,N)=1}}\frac{1}{d^{2}Q_d}\min(1,d/t^{1/3}) = t^{-1/6}\sum_{\substack{d\leq t^{1/3}\\(d,N)=1}}\frac{1}{dQ_d} + t^{1/6}\sum_{\substack{d> t^{1/3}\\(d,N)=1}}\frac{1}{d^2Q_d}.
\end{align*} 
Note that $Q_d^{-1} = \sum_{a\mid d}\mu^2(a) \prod_{p\mid a}(Q_p^{-1}-1)$. From this we see that \begin{align*}
    \sum_{d\leq X}Q_d^{-1} &= \sum_{a\leq X}\mu^2(a)\lfloor X/a\rfloor \prod_{p\mid a}(Q_p^{-1}-1)\\
    &\leq X\sum_{a\leq X}\frac{\mu^2(a)}a \prod_{p\mid a}(Q_p^{-1}-1) \leq X\prod_{p}\left(1+\frac{Q_p^{-1}-1}{p}\right)\ll X
\end{align*}
since $Q_p = 1 + O(p^{-1})$. Partial summation then shows \begin{align*}
    t^{-1/6}\sum_{\substack{d\leq t^{1/3}\\(d,N)=1}}\frac{1}{dQ_d} + t^{1/6}\sum_{\substack{d> t^{1/3}\\(d,N)=1}}\frac{1}{d^2Q_d}\ll t^{-1/6}\log t.
\end{align*}
To prove \cref{corollary:sign_change} we will look at the leading term in the sum defining $\GG(x)$ and perform numerical estimates on the remainder. We have \begin{align*}
    \GG(x) = \cos\left(2\pi n x + \frac{\pi(n-1)}{4}\right) + R(x),
\end{align*}
where \begin{align*}
    \abs {R(x)}\leq \zeta^{S}((n^2-1)/2)\prod_{q\notin S}\left(1 + \frac{1}{q^{(n+1)/2}Q_q}\right) - 1.
\end{align*}
Then note that \begin{align*}
    Q_p = \prod_{j = 1}^n(1-p^{-j})\geq (1-p^{-1})(1-\sum_{j=2}^{\infty}p^{-j}) = 1-p^{-1}-p^{-2}.
\end{align*}
For $p=2$ this gives $Q_2\geq \frac14$ and for $p\geq3$ we get $Q_p\geq \frac12$. Assume first that $n\geq5$. Then \begin{align*}
    \abs {R(x)}\leq \zeta(12)\frac32\prod_{p\ne2}(1 + 2p^{-3})-1.
\end{align*}
Since $1+2x\leq (1-x)^{-2}$, we may bound the product by $(\frac{7}{8}\zeta(3))^2$. Using a calculator we see that \begin{align*}
    \abs{R(x)}\leq\zeta(12)\frac32\left(\frac{7}{8}\zeta(3)\right)^2 - 1 < 0.67<1.
\end{align*}
In the case $n =3$ and $2\in S$ we similarly obtain \begin{align*}
    \abs{R(x)}\leq\zeta(4)\left(\frac{3}{4}\zeta(2)\right)^2 - 1 < 0.65<1.
\end{align*}
This proves the corollary except in the case $n=3$, $2\notin S$. This case requires some more computation. Assume $n=3$, $2\notin S$ now. Note that also by assumption $3\notin S$. Let \begin{align*}
    A = \sum_{d\geq1}\frac{\mu^2(d)}{d^2Q_d}\sum_{\substack{k\geq1\\(k,d)=1}}\frac{1}{k^4} = \zeta(4)\prod_{p}\left(1+\frac{1-p^{-4}}{p^2Q_p}\right)<2.47,
\end{align*}
where the last inequality was checked by a computer. Then \begin{align*}
    A - \GG(x) \geq \sum_{\substack{d\geq 1\\ (d,N) = 1}}\sum_{\substack{k\geq1\\(k,Nd) = 1}}\frac{\mu^2(d)+\mu(d)\sin\left(\frac{2\pi nkx}{d}\right)}{k^{4}d^{2}Q_d}\geq\sum_{d\mid 6}\sum_{\substack{1\leq k\leq 2\\(k,d) = 1}}\frac{1+\mu(d)\sin\left(\frac{2\pi nkx}{d}\right)}{k^{4}d^{2}Q_d}.
\end{align*}
Denote the right side by $H(x)$. Then using a computer one can check that for $j\in \Z$, \begin{align*}
    H\left(\frac{j}{3}+\frac{1}{15}\right)\geq\min_{k=0,\dots,5}H\left(\frac{k}{3}+\frac{1}{15}\right)>2.475.
\end{align*}
Hence, from $A<2.47$, we get $\GG\left(\frac{j}{3}+\frac{1}{15}\right)<0$ for any $j\in\Z$. Then using that $\GG$ is odd, we also get $\GG\left(\frac{j}{3}-\frac{1}{15}\right)>0$ for every $j\in\Z$. The corollary follows also in this case.


\section{Comparison with $\GL_2$}\label{section:GL2}
In this section we are going to show by example that for analogous families on $\GL_2$ there does not exist an adelic murmuration density for which \cref{theorem:pointwise_murmuration} holds. Let $\ell$ be an odd prime and $a$ any integer. Let $\FF_{a,\ell} = \FF_{a, \{\ell\}}$ be defined as in \cref{section:results}, but with $n = 2$, and with the change that at $\infty$ we only require $\pi_\infty$ to be $\SO(2)$-spherical, rather than $O(2)$-spherical. This is because this is one of the families considered in \cite{TomMDAMM}. However one can easily modify it to consider only $O(2)$-spherical representations (i.e.\ even Maass forms), or some of the other families considered in \cite{TomMDAMM}.

For any $f\in C_c^\infty(\PGL_2(\R)//\PSO(2))$, define as before: \begin{align*}
     \AA_f(a, P) := \frac{\displaystyle\sum_{\pi\in\FF_{a,\ell}}h_f(\pi_\infty){\epsi(\pi)}\sqrt P\lambda_P(\pi)}{\displaystyle\sum_{\pi\in\FF_{a,\ell}}h_f(\pi_\infty)}.
\end{align*}
Note here we can ignore the complex conjugate on the root number, since these representations have root number $\pm1$. Let $X_a = \ell^a$. We choose a test function $f$ such that $f(1)>0$ and its Abel transform (defined in \cite{TomMDAMM}) $Q_f$ has its support in $[0,1]$ and $Q_f(0)>0$. We only consider odd exponents $a$. It follows from \cite[Propositions 3.8, 3.9]{TomMDAMM}\footnote{Note that there we use the variable $a$ slightly differently.} that when $P/X_a<\ell^{-2}$, we have\begin{align*}
    \AA_f(a, P) = (1+o(1))\frac{3Q_f(0)}{\pi f(1)(1-\ell^{-2})}\sqrt{\frac{P}{X_a}}L(1,\psi_{4\ell P}).
\end{align*}
We won't define what $\psi_D$ is here, but it suffices to note that if $P\ne2,\ell$ and $\ell P\equiv3\bmod 4$, then it is the usual quadratic character $\psi_{4\ell P}(d) = \legendre{4\ell P}{d}$. Take $\ell$ to be any prime with $\ell\equiv3\bmod 4$.

We will use the following fact obtained from \cite[Theorem 4.1]{BMOPF} with $\Delta = 4\ell$, $c = 1$, $d = 8\ell$: There are infinitely many primes $P$ with $P\equiv 1\bmod 4$ and \begin{align*}
    L(1,\psi_{4\ell P}) \gg_\ell\log\log P.
\end{align*}
For each such prime $P$, choose $a$ to be the smallest odd integer such that $\ell^a>\ell^2P$. Then $\ell^{-4}\leq \frac{P}{X_a}<\ell^{-2}$, and hence \begin{align*}
    \AA_f(a, P) \gg_{f, \ell}\log\log P.
\end{align*}

In particular, this means that there is no compact space $\XX^\infty$ with some embedding $\Z[1/\ell]_{>0}\to \XX := \R_{>0}\times \XX^\infty$ and a continuous function $\MM$ on $\R_{>0}\times\XX^\infty$ such that \cref{theorem:pointwise_murmuration} holds in this context. The main difference is that when $n\geq3$ there are middle coefficients in the characteristic polynomial that we average over, and it appears that it is this averaging that causes the pointwise limit to exist.

\printbibliography

\end{document}